\documentclass[11pt]{article}
\usepackage[utf8]{inputenc}
\usepackage[T1]{fontenc}
\usepackage{lmodern}
\usepackage{microtype}
\usepackage[margin=1in]{geometry}
\usepackage{amsmath,amssymb,amsthm}
\usepackage[round]{natbib}
\usepackage{graphicx}
\usepackage{booktabs}
\usepackage{float}
\usepackage{pgfplots}
\pgfplotsset{compat=1.18}
\usepgfplotslibrary{groupplots}
\usepackage{enumitem}
\setlist[enumerate]{topsep=3pt,itemsep=1pt,parsep=0pt}
\usepackage{url}
\usepackage[hidelinks]{hyperref}

\newcommand{\R}{\mathbb{R}}
\newcommand{\Z}{\mathbb{Z}}
\newcommand{\X}{X}
\newcommand{\Sg}{\Sigma}
\newcommand{\U}{U}
\newcommand{\F}{F}
\newcommand{\one}{\mathbf{1}}

\theoremstyle{plain}
\newtheorem{thm}{Theorem}
\newtheorem{lem}{Lemma}
\newtheorem{cor}{Corollary}
\theoremstyle{definition}
\newtheorem{defn}{Definition}
\newtheorem{rem}{Remark}

\title{The Limit of Grid-Based Dynamic Programming\\ Near an Unstable Equilibrium}

\author{%
  Nicol{\'a}s D. Romero\thanks{Universidad de San Andr{\'e}s, San Fernando, Buenos Aires, Argentina.
    \texttt{romeron@udesa.edu.ar}}
  \and
  Gabriel Torre\thanks{Universidad de San Andr{\'e}s and Universidad de Buenos Aires, Argentina.
    \texttt{torreg@udesa.edu.ar}}
  \and
  Roberto A. Bunge\thanks{Universidad de San Andr{\'e}s and CONICET, San Fernando, Buenos Aires, Argentina.
    \texttt{rbunge@udesa.edu.ar}}
  \and
  Juan Giribet\thanks{Universidad de San Andr{\'e}s and CONICET, San Fernando, Buenos Aires, Argentina.
    \texttt{jgiribet@udesa.edu.ar}}%
}
\date{}

\begin{document}

\maketitle

\begin{abstract}
This paper studies the policy produced by grid-based dynamic programming with barycentric interpolation near an
unstable equilibrium, for discrete-time optimal control problems with nonlinear dynamics and quadratic cost, and
develops methods for the analysis of its stability. Such a policy is a finite table, which, unlike a neural network,
can be checked point by point. It is known that, as the grid is refined, the value function converges to the optimal
one. Nevertheless, the interpolated policy may fail to stabilize the equilibrium however fine the grid, even when the
linear--quadratic regulator (LQR) stabilizes it. A first result shows that, near the equilibrium, the policy is, to
first order, a linear state feedback, with a gain read from the table one cell away from it, and that the spectral
radius of the resulting closed loop decides stability. The main result is the proof that, under a nondegeneracy
condition, beyond a certain resolution the gain of the policy obtained by dynamic programming stops changing. It
becomes fixed at the gain of a limit problem that depends on the dynamics only through the linearization, so it is the same for the
nonlinear system as for its linearization, and it need not be the LQR gain. If the limiting closed-loop matrix has
spectral radius greater than $1$, then, under the same nondegeneracy condition, the interpolated policy fails to stabilize
the equilibrium at every sufficiently fine resolution. On the double pendulum the gain is constant over the finest grids
tested and leaves the equilibrium unstable, although with small action steps the LQR gain rounded to the action grid stabilizes it. On the
double pendulum on a cart, a chaotic, underactuated system with a six-dimensional state, dynamic programming on $2.4
\times 10^8$ grid points swings both pendulums up from hanging down to near the upright position, where switching to
an LQR makes the state converge.

\end{abstract}


\section{Introduction}\label{sec:intro}

In applications where a failure costs human lives or very expensive equipment, such as aeronautics, control software
must be certified by demonstrating that it does what is specified~\citep{rtca2011do178c}. This justifies developing
control methods whose behavior can be verified. A policy computed by dynamic
programming on a grid is a finite table, which can be checked point by point. In contrast, a neural network is considerably harder
to verify~\citep{easa2024concept}. In the ACAS Xu aircraft collision avoidance system, compressing the dynamic programming table into a neural
network turned its verification into a research problem~\citep{julian2016policy,katz2017reluplex}.

Grid-based dynamic programming approximates the control problem by a Markov chain whose transition probabilities are
the weights of barycentric
interpolation~\citep{capuzzo1983discrete,falcone1987numerical,munos1998barycentric,munos2002variable}, and it is the
basis of reinforcement learning methods that approximate the value function on a grid~\citep{gordon1995stable}. In
settings close to ours, the value function converges to the optimal one as the grid is
refined~\citep{bertsekas1975convergence,grune1997adaptive}. This is not enough to decide stability, because one cell
away from the equilibrium the choice between one action and another changes the cost by an amount of order
$\delta^2$, where $\delta$ is the side of a cell, while the known error bounds are no better than order $\delta$.
For feedbacks computed on a partition of the state space~\citep{grune2005set} and for approximate or truncated value
iteration~\citep{heydari2018stability,postoyan2019stability,granzotto2021when,granzotto2026value}, the existing results are sufficient
conditions for practical stability, or for asymptotic stability under stronger assumptions on the error. For Zubov's
equation, the singularity at the equilibrium gives the grid scheme a spurious solution on arbitrarily fine
grids~\citep{camilli2001regularization}. Here the value converges, and it is the policy that fails.

Studying this scale, in discrete time, with nonlinear dynamics and quadratic cost, and refining the grid with the
action step proportional to the side of the cell, we show that near the equilibrium the policy is, to first order,
$u = \hat K^\delta x$, with $\hat K^\delta$ computed from the $2d$ grid points neighboring the equilibrium (Definition~\ref{def:gain}), and that
$\rho(A + B\hat K^\delta)$ decides stability (Theorem~\ref{thm:localcrit}).
The main result (Theorem~\ref{thm:refine} and Corollary~\ref{cor:gain}) is that, measured in cells, dynamic programming tends to a discrete problem that depends
on the dynamics only through the linearization, and whose gain need not coincide with that of the LQR. Under a nondegeneracy condition,
beyond a certain resolution $\hat K^\delta$ stays fixed at the gain of that problem, the same for the nonlinear system
as for its linearization, and if the closed loop with it is unstable, no sufficiently fine grid stabilizes the equilibrium. This is
not an effect of quantizing the action, because on the double pendulum, with small action steps, the LQR gain rounded
to the action grid stabilizes the equilibrium, and the gain of dynamic programming does not.
Nor is it the effect of quantized feedback, where a uniform quantizer gives only practical
stability~\citep{delchamps1990stabilizing}. Our feedback is interpolated instead, and if
$\rho(A + B\hat K^\delta) < 1$ the origin is locally exponentially stable.

\section{Grid-Based Dynamic Programming}\label{sec:framework}

This section sets up the grid, the actions, the model, and the dynamic programming problem solved on
the grid, in discrete time. We assume that the grid cells are cubes. If they are not in physical units, it suffices
to rescale each coordinate. We use the following notation: $\|x\|$ is the largest coordinate of $x$ in absolute
value and $|x|$ the Euclidean norm; for a matrix $L$, $\|L\| = \max_i \sum_j |L_{ij}|$ is the largest absolute row
sum, and $\|Lx\| \le \|L\|\,\|x\|$; $\rho(L)$ is the spectral radius of $L$; $e_i$ is the $i$-th canonical vector; $Q \succeq 0$
and $Q \succ 0$ mean positive semidefinite and positive definite; $(a)_+ = \max(a,0)$.

\begin{defn}[Grid]\label{def:grid}
For an integer $M \ge 1$ and a resolution $\delta > 0$, the state space is the box $\X^\delta = [-\delta M, \delta M]^d$
and the grid points are $\Sg^\delta = \{\delta k : k \in \{-M,\dots,M\}^d\}$, with $2M+1$ points per dimension and cells
of side $\delta$. The origin is a grid point.
\end{defn}

\begin{defn}[Actions]\label{def:actions}
For an integer $n \ge 1$ and a $\kappa > 0$, the actions are $\U^\delta = \{\kappa\delta\, j : j \in \{-n,\dots,n\}^m\}$.
Each component takes $2n+1$ values, with step $\Delta u = \kappa\delta$ proportional to the cell, and $0$ is an action.
\end{defn}

\begin{defn}[Barycentric coordinates]\label{def:lambda}
$\lambda^\delta_\xi(x) = \prod_{i=1}^d \big(1 - |x_i - \xi_i|/\delta\big)_+$ for $x \in \X^\delta$ and $\xi \in \Sg^\delta$.
A function $W : \Sg^\delta \to \R$ is extended to $\X^\delta$ by
$W(x) = \sum_{\xi} \lambda^\delta_\xi(x)\, W(\xi)$.
\end{defn}

\noindent The weights satisfy $\lambda^\delta_\xi(x) \ge 0$, $\sum_\xi \lambda^\delta_\xi(x) = 1$, and $\sum_\xi \lambda^\delta_\xi(x)\,\xi = x$. They are continuous in $x$,
and only the $2^d$ corners of the cell containing $x$ have nonzero weight. At a grid point,
$\lambda^\delta_\xi(\xi') = \one[\xi = \xi']$.

\begin{defn}[Model]\label{def:model}
\leavevmode
\begin{enumerate}
  \item[(i)] \emph{Dynamics:} $x_{t+1} = f(x_t,u_t)$, with $f : \R^d \times \R^m \to \R^d$ and $u \in \U^\delta$. The
        successor of $\xi$ under the action $u$ is $\eta(\xi,u) = f(\xi,u)$.
  \item[(ii)] \emph{Reward:} $r^\delta(x,u) = \bar c^\delta - x^\top Q x - u^\top R u$, with $Q \succeq 0$, $R \succ 0$, and
        $\bar c^\delta$ the maximum cost in the box. Transitions leaving the state box terminate the episode and
        receive zero continuation value. Equivalently, in the cost formulation of Definition~\ref{def:costs}, such
        transitions incur the terminal cost $E_M = \bar c_M/(1-\gamma)$. This penalty does not, in general, prevent
        leaving the box from being optimal.
  \item[(iii)] \emph{Discount:} $\gamma \in (0,1)$.
\end{enumerate}
\end{defn}

\paragraph{Assumptions (H).}\hypertarget{hyp:H}{}
\begin{enumerate}[itemsep=0pt,topsep=2pt,leftmargin=3.2em]
  \item[(H$_f$)] $f(0,0) = 0$ and $f$ is differentiable at $(0,0)$, with $A = \partial_x f(0,0)$ and
        $B = \partial_u f(0,0)$.
  \item[(H$_c$)] $Q \succ 0$.
  \item[(H$_s$)] $(A,B)$ is stabilizable.
\end{enumerate}

\begin{rem}\label{rem:h}
Let $h(x,u) = f(x,u) - Ax - Bu$, so that $f(x,u) = Ax + Bu + h(x,u)$. Differentiability at $(0,0)$ means that
for every $\varepsilon > 0$ there is an $r(\varepsilon) > 0$ such that
\begin{equation}\label{eq:h}
  \|h(x,u)\| \le \varepsilon\,\big(\|x\| + \|u\|\big) \qquad\text{if } \|x\| + \|u\| \le r(\varepsilon).
\end{equation}
\end{rem}

\begin{defn}[Discretized MDP]\label{def:mdp}
As in~\citet{munos2002variable}, the states are the grid points, and from $\xi$ under the action $u$ the chain jumps to
$\xi'$ with probability $p(\xi'\,|\,\xi,u) = \lambda^\delta_{\xi'}(\eta(\xi,u))$, if $\eta(\xi,u) \in \X^\delta$. For
$W : \Sg^\delta \to \R$, the value of choosing $u$ at $\xi$ and the dynamic programming operator are
\begin{align*}
  G_W(\xi,u) &= r^\delta(\xi,u) + \gamma\, \one\big[\eta(\xi,u) \in \X^\delta\big]
    \sum_{\xi'} p(\xi'\,|\,\xi,u)\, W(\xi'),\\[-4pt]
  \F^\delta[W](\xi) &= \max_{u \in \U^\delta} G_W(\xi,u).
\end{align*}
\end{defn}

\begin{lem}[$\F^\delta$ is a contraction]\label{lem:contraction}
$\max_\xi |\F^\delta[W](\xi) - \F^\delta[W'](\xi)| \le \gamma\,\max_\xi |W(\xi) - W'(\xi)|$, so $\F^\delta$ has a unique
fixed point $V^\delta$~\citep{munos2002variable}.
\end{lem}

\begin{defn}[Policy]\label{def:tiebreak}
\leavevmode
\begin{enumerate}[itemsep=3pt]
  \item[(i)] \emph{Optimal actions:} for each $\xi \in \Sg^\delta$, $J^\delta(\xi) \subseteq \U^\delta$ is the set of
        actions that maximize $G_{V^\delta}(\xi,\cdot)$.
  \item[(ii)] \emph{Symmetric tie-breaking:} let $s(\xi) \in \{-1,1\}$ be the sign of the first nonzero coordinate of
        $\xi$ (and $s(0) = 1$). $\pi^\delta(\xi)$ is, among the elements of $J^\delta(\xi)$ of minimal Euclidean norm, the
        $u$ for which $s(\xi)\,u$ is smallest in lexicographic order. With $m = 1$: the optimal action closest to $0$,
        and if $u$ and $-u$ tie, the one with sign opposite to $s(\xi)$.
  \item[(iii)] \emph{Interpolated policy and closed loop:} $\pi^\delta(x) = \sum_\xi \lambda^\delta_\xi(x)\, \pi^\delta(\xi)$,
        and the closed loop is $x_{t+1} = f\big(x_t, \pi^\delta(x_t)\big)$ while $x_t \in \X^\delta$.
\end{enumerate}
\end{defn}

\begin{defn}[Grid refinement]\label{def:refine}
We fix $\ell > 0$, the maximum of the state space (Definition~\ref{def:grid}); $\kappa > 0$, the action step measured
in cells (Definition~\ref{def:actions}); and $\bar u > 0$, the maximum allowed action. Refining means increasing $M$
with $\delta = \ell/M$, $\Delta u = \kappa\delta$, and $n$ the integer closest to $\bar u/(\kappa\delta)$.
\end{defn}

\section{The Policy Near the Equilibrium}\label{sec:local}

This section studies the policy within one cell of the origin. At the origin the only optimal action is $0$
(Lemma~\ref{lem:origin}). In the cells that touch the origin, the interpolated policy is, to first order, a linear
state feedback, whose gain is read from the $2d$ grid points adjacent to the origin (Lemma~\ref{lem:locallin}). With
that gain, if the closed loop of the linearization has spectral radius less than $1$ the origin is stable, and if it
is greater than $1$ it is unstable (Theorem~\ref{thm:localcrit}).

\begin{lem}[Zero action at the origin]\label{lem:origin}
If $f(0,0) = 0$, then $J^\delta(0) = \{0\}$, so $\pi^\delta(0) = 0$.
\end{lem}
\begin{proof}
Since $x^\top Q x + u^\top R u \ge 0$, every reward is at most $\bar c^\delta$, and leaving the box leaves future value
$0$, so $V^\delta \le \bar c^\delta/(1-\gamma)$. The origin is a grid point and, since $f(0,0) = 0$, a
fixed point under the action $0$, with reward $\bar c^\delta$ at every step, so $V^\delta(0) = \bar c^\delta/(1-\gamma)$. An action $u \ne 0$ gives
$G_{V^\delta}(0,u) \le \bar c^\delta - u^\top R u + \gamma\,\bar c^\delta/(1-\gamma) < V^\delta(0)$. Hence
$J^\delta(0) = \{0\}$ and $\pi^\delta(0) = 0$.
\end{proof}

\begin{defn}[Axis gain]\label{def:gain}
For a fixed resolution $\delta$, we write $\pi = \pi^\delta$. The axis gain is the matrix $\hat K^\delta \in \R^{m\times d}$
whose column $i$ is $\pi(\delta e_i)/\delta$. Since $\pi(\delta e_i) \in \U^\delta$ is an integer multiple of $\kappa\delta$, every entry of $\hat K^\delta$ is an
integer multiple of $\kappa$.
\end{defn}

\begin{lem}[Local linearity]\label{lem:locallin}
Assume that $\pi(0) = 0$ and that $\pi(-\delta e_i) = -\pi(\delta e_i)$ for each $i$. Then, for every $x$ with
$\|x\| \le \delta$,
\[
  \pi(x) = \hat K^\delta x + N(x),\qquad |N(x)| \le C_N\,\big(\|x\|/\delta\big)^2,\qquad
  C_N = 3^d \max_{\xi \in \{-1,0,1\}^d} |\pi(\delta\xi)| .
\]
In particular, $\pi$ is differentiable at the origin with derivative $\hat K^\delta$.
\end{lem}

\begin{proof}
Let $\sigma_i = \operatorname{sign}(x_i)$ (with $\sigma_i = +1$ if $x_i = 0$) and $\theta_i = |x_i|/\delta \in [0,1]$.
Since $|x_i| \le \delta$, $\lambda^\delta_\xi(x) \ne 0$ only if each $\xi_i \in \{0, \sigma_i\delta\}$, that is,
$\xi = \delta\,\sigma\odot c$ with $c \in \{0,1\}^d$ ($\odot$ is the coordinatewise product). For those points,
$1 - |x_i - \delta\sigma_i c_i|/\delta$ equals $\theta_i$ if $c_i = 1$ and $1 - \theta_i$ if $c_i = 0$, so
\[
  \pi(x) = \sum_{c \in \{0,1\}^d} \Big(\prod_i \theta_i^{c_i}(1-\theta_i)^{1-c_i}\Big)\, \pi(\delta\,\sigma \odot c).
\]
Hence $\pi(x) = \sum_{S \subseteq \{1..d\}} \alpha_S \prod_{i\in S}\theta_i$ is multilinear in $\theta$,
with $\alpha_S = \sum_{T\subseteq S} (-1)^{|S|-|T|}\,\pi(\delta\,\sigma\odot \one_T)$. By hypothesis,
$\alpha_\emptyset = \pi(0) = 0$ and $\alpha_{\{i\}} = \pi(\delta\sigma_i e_i) = \sigma_i\,\pi(\delta e_i)$, so the
linear term is $\sum_i \theta_i\sigma_i\pi(\delta e_i) = \sum_i x_i\,\pi(\delta e_i)/\delta = \hat K^\delta x$. In
the remainder, $|S| \ge 2$ and $\prod_{i\in S}\theta_i \le (\|x\|/\delta)^2$. Moreover,
$|\alpha_S| \le 2^{|S|}\max|\pi|$ and $\sum_S 2^{|S|} = 3^d$.
\end{proof}

\begin{thm}[Local criterion]\label{thm:localcrit}
Assume \hyperlink{hyp:H}{(H$_f$)}, that $\pi(0) = 0$, and that $\pi(-\delta e_i) = -\pi(\delta e_i)$ for each $i$. Let
$L = A + B\hat K^\delta$, and let $\rho(L)$ be its spectral radius.
\begin{enumerate}
  \item[(a)] If $\rho(L) < 1$, the origin is locally exponentially stable for the closed loop.
  \item[(b)] If $\rho(L) > 1$, the origin is unstable (it is not stable in the sense of Lyapunov).
\end{enumerate}
\end{thm}

\noindent The closed loop is $\varphi(x) = f(x,\pi(x)) = Lx + g(x)$, with $g(x) = B\,N(x) + h(x,\pi(x))$. By
Lemma~\ref{lem:locallin}, the first term is of order $|x|^2$; by~\eqref{eq:h}, the second is $o(|x|)$. Thus
$g(x) = o(|x|)$, and if $\varphi$ is continuous the theorem is the classical principle of stability by
linearization~\citep[Corollary~4.34 and Theorem~4.38]{elaydi2005introduction}.
In the linear case $h = 0$ and $g$ is of order $|x|^2$. Since \hyperlink{hyp:H}{(H$_f$)} does not require $f$ to be
continuous away from the origin, the proof, given in Appendix~\ref{app:local}, uses only $g = o(|x|)$. Part (b) is the following lemma.

\begin{lem}[Instability by linearization]\label{lem:unstable}
Let $\varphi(x) = Lx + g(x)$, defined on a neighborhood of the origin, with $\rho(L) > 1$ and $g(x) = o(|x|)$. Then
there is an $r > 0$ such that, arbitrarily close to the origin, there are initial conditions whose trajectory leaves
the ball of radius $r$, so the origin is unstable.
\end{lem}

Theorem~\ref{thm:localcrit} gives the verdict at a fixed resolution, but not how $\hat K^\delta$ changes
under refinement. If the gain changed with every grid, the verdict could change too, and a finer grid could stabilize
the equilibrium. The next section shows that, under a nondegeneracy condition, both stop changing.

\section{The Limit Problem}\label{sec:result}

Measured in cells, dynamic programming at resolution $\delta$ is a
problem $P_M$ (Definition~\ref{def:PM}), and under refinement it tends to a limit problem $P_\infty$
(Definition~\ref{def:limit}). With the cost matrices, the discount factor, the action step measured in cells, and the
interpolation rule held fixed, $P_\infty$ depends on the nonlinear dynamics only through their linearization $(A,B)$.
Theorem~\ref{thm:refine} shows that, at each point where the optimal action of $P_\infty$ is unique, from some
resolution on the optimal action of $P_M$ is that of $P_\infty$. In particular, if this holds at each $e_i$, the
axis gain stays fixed at that of $P_\infty$, and with it the verdict of Theorem~\ref{thm:localcrit}
(Corollary~\ref{cor:gain}).

\begin{defn}[Problem in cells]\label{def:PM}
Let $h$ be the remainder of Remark~\ref{rem:h} and $\delta = \ell/M$. For $k \in \{-M,\dots,M\}^d$ and
$v \in \kappa\{-n,\dots,n\}^m$, we define
\[
  \eta_M(k,v) = f(\delta k, \delta v)/\delta,\qquad e_M(k,v) = h(\delta k, \delta v)/\delta,
\]
so that $\eta_M(k,v) = Ak + Bv + e_M(k,v)$. $P_M$ is the problem with states $\{-M,\dots,M\}^d$, actions
$\kappa\{-n,\dots,n\}^m$, successor $\eta_M(k,v)$, probabilities $\lambda^1_{k'}(\eta_M(k,v))$, reward
$r_M(k,v) = \bar c_M - k^\top Q k - v^\top R v$ with $\bar c_M = \bar c^\delta/\delta^2$, box $[-M,M]^d$, and discount
$\gamma$. $V_M$, $J_M$, $\pi_M$, and $\hat K_M$ are its value, its optimal actions, its policy, and its axis gain.
\end{defn}

\noindent By Lemma~\ref{lem:cells}, measured in cells, dynamic programming at resolution $\delta$ is $P_M$. In the linear case
$e_M = 0$, and $P_M$ depends on $\delta$ only through $M$ and $n$, so refining does not change the problem near the
origin. It only moves the boundary away and lengthens the list of actions. In the nonlinear case the successor also
changes, but at a fixed number of cells from the origin the physical distance goes to zero, and with it the error
$e_M$.

Under refinement, the maximum reward $\bar c_M = \bar c^\delta/\delta^2$ grows without bound, and with it $V_M$, so the
value of $P_M$ has no finite limit. What can have a limit is what is lost with respect to that maximum reward, that
is, the cost. Let $c(k,v) = k^\top Q k + v^\top R v$ be the stage cost.

\begin{defn}[Costs]\label{def:costs}
Let $E_M = \bar c_M/(1-\gamma)$ and $U_M = E_M - V_M$. For $k$ and $v$, with $\eta = \eta_M(k,v)$ and $\X = [-M,M]^d$
the box of $P_M$, let
\[
  H_M(k,v) = c(k,v) + \gamma
  \begin{cases}
    \sum_{k'} \lambda^1_{k'}(\eta)\,U_M(k') & \text{if } \eta \in \X,\\[2pt]
    E_M & \text{if } \eta \notin \X.
  \end{cases}
\]
Lemma~\ref{lem:costs} shows that $U_M$ is the optimal cost of $P_M$ and that $H_M(k,v)$ is the cost of choosing $v$ at
$k$.
\end{defn}

\begin{defn}[Limit problem]\label{def:limit}
The limit problem $P_\infty$ is the problem of the linearization $x_{t+1} = Ax_t + Bu_t$, measured in cells (cells of
side $1$) and without a box: states $k \in \Z^d$, actions $u \in \kappa\Z^m$, successor $Ak + Bu$, probabilities
$\lambda^1_{k'}(Ak + Bu)$, stage cost $c$, and discount $\gamma$. Its optimal cost $U_\infty(k)$ is the infimum, over all
policies, of the expected discounted cost from $k$. Its optimal actions $J_\infty(k)$ are those that minimize
\[
  H_\infty(k,u) = c(k,u) + \gamma\sum_{k'} \lambda^1_{k'}(Ak + Bu)\,U_\infty(k'),
\]
its policy $\pi_\infty$ chooses among them with the tie-breaking of Definition~\ref{def:tiebreak}, and its axis gain
$\hat K_\infty$ has column $i$ equal to $\pi_\infty(e_i)$.
\end{defn}

\noindent In $P_M$, with finitely many states and bounded rewards, the value $V_M$ is the unique fixed point of the
Bellman equation (Lemma~\ref{lem:contraction}). In $P_\infty$ the states are infinitely many and the stage cost is
unbounded, because $c(k,u) \ge k^\top Q k$ and $Q \succ 0$, so that argument does not apply, and $U_\infty$ is defined
directly as an infimum over policies. Since the costs are nonnegative, $U_\infty$ still satisfies the Bellman equation $U_\infty(k) = \min_u H_\infty(k,u)$, and the actions that
minimize it are the optimal ones (Lemma~\ref{lem:costs}). By Lemmas~\ref{lem:ceiling} and~\ref{lem:cand}, $U_\infty$ is
finite and $J_\infty(k)$ is nonempty, so $\pi_\infty$ and $\hat K_\infty$ are well defined. The core of this work
is that, under refinement, dynamic programming on $f$ measured in cells tends to $P_\infty$, which is linear even if $f$
is not and depends on $f$ only through $A$ and $B$. The next theorem makes this precise at any finite set of points,
and its corollary reads it at the points $\pm e_i$. From some resolution on, the axis gain is that of $P_\infty$, and
$\rho(A + B\hat K_\infty)$ decides whether the grid stabilizes the equilibrium.

\begin{thm}[The policy under refinement]\label{thm:refine}
Assume \hyperlink{hyp:H}{(H)}. Let $S \subset \Z^d$ be a finite set such that, in the limit problem, $J_\infty(k)$ has
a single element for each $k \in S$. Then there exists $M_0$ such that, for every $M \ge M_0$ of the refinement and
every $k \in S$,
\[
  J_M(k) = J_\infty(k), \qquad\text{that is,}\qquad \pi^\delta(\delta k) = \delta\,\pi_\infty(k) \quad\text{with } \delta = \ell/M .
\]
\end{thm}

\begin{proof}
We use the lemmas of Section~\ref{sec:lemmas}. By Lemma~\ref{lem:cells}, dynamic programming at resolution $\delta$,
measured in cells, is a problem $P_M$ with $M = \ell/\delta$ cells per half-axis, and
$\pi^\delta(\delta k) = \delta\,\pi_M(k)$.

Fix $k \in S$. By hypothesis, $J_\infty(k)$ has a single element, $u^*_k = \pi_\infty(k)$. Since $J_\infty(k)$ are the
actions that minimize $H_\infty(k,\cdot)$, $H_\infty(k,u^*_k) < H_\infty(k,u)$ for every $u \ne u^*_k$. By
Lemma~\ref{lem:cand}, it suffices to look at the finite set $F(k)$, which contains $u^*_k$ and, for $M \ge M_1(k)$,
the optimal actions of $P_M$ at $k$. If $F(k) = \{u^*_k\}$, then $J_M(k) = \{u^*_k\}$ for $M \ge M_1(k)$, and we take
$M_0(k) = M_1(k)$. Otherwise, since $F(k)$ is finite, the smallest advantage of $u^*_k$,
\[
  g_k = \min_{u \in F(k),\, u \ne u^*_k} \big[H_\infty(k,u) - H_\infty(k,u^*_k)\big],
\]
is positive. By Lemma~\ref{lem:conv}, applied to each of the finitely many actions of $F(k)$, there is an
$M_0(k) \ge M_1(k)$ such that, for $M \ge M_0(k)$, $|H_M(k,u) - H_\infty(k,u)| < g_k/2$ for every $u \in F(k)$. Then,
for every $u \in F(k)$ other than $u^*_k$,
\begin{align*}
  H_M(k,u^*_k) &< H_\infty(k,u^*_k) + g_k/2 && \text{(Lemma~\ref{lem:conv})}\\
               &\le H_\infty(k,u) - g_k/2 && \text{(definition of $g_k$)}\\
               &< H_M(k,u) && \text{(Lemma~\ref{lem:conv})}.
\end{align*}
Thus $u^*_k$ is the only action of $F(k)$ that minimizes $H_M(k,\cdot)$, and since the optimal actions of $P_M$ lie in
$F(k)$, it is the only optimal action of $P_M$ at $k$. In both cases $J_M(k) = \{u^*_k\} = J_\infty(k)$ for
$M \ge M_0(k)$, so $\pi_M(k) = \pi_\infty(k)$ and $\pi^\delta(\delta k) = \delta\,\pi_M(k) = \delta\,\pi_\infty(k)$.
Since $S$ is finite, $M_0 = \max_{k \in S} M_0(k)$ serves for every $k \in S$.
\end{proof}

\begin{cor}[The axis gain under refinement]\label{cor:gain}
Assume \hyperlink{hyp:H}{(H)} and that, in the limit problem, $J_\infty(e_i)$ has a single element for each $i$.
Then there exists $\delta_0 > 0$ such that, for every $\delta \le \delta_0$ of the refinement:
\begin{enumerate}
  \item[(i)] $\hat K^\delta = \hat K_\infty$, the axis gain of the limit problem;
  \item[(ii)] if $\rho(A + B\hat K_\infty) > 1$, the grid does not stabilize the equilibrium; if
        $\rho(A + B\hat K_\infty) < 1$, it stabilizes it.
\end{enumerate}
\end{cor}

\begin{proof}
By Lemma~\ref{lem:symlim}, $J_\infty(-e_i) = -J_\infty(e_i)$ also has a single element, $-\pi_\infty(e_i)$, so
Theorem~\ref{thm:refine} applies to the $2d$ points $S = \{\pm e_i\}$. Let $M_0$ be the one it gives, and
$\delta_0 = \ell/M_0$. For every $\delta \le \delta_0$ of the refinement, $M = \ell/\delta \ge M_0$, and
\[
  \pi^\delta(\delta e_i) = \delta\,\pi_\infty(e_i),\qquad \pi^\delta(-\delta e_i) = -\delta\,\pi_\infty(e_i)
  \qquad\text{for each } i .
\]
\begin{enumerate}
  \item[(i)] Column $i$ of $\hat K^\delta$ is $\pi^\delta(\delta e_i)/\delta = \pi_\infty(e_i)$, which is column $i$ of
        $\hat K_\infty$.
  \item[(ii)] By the two identities, $\pi^\delta(-\delta e_i) = -\pi^\delta(\delta e_i)$. Also, $\pi^\delta(0) = 0$ by
        Lemma~\ref{lem:origin}. The hypotheses of Theorem~\ref{thm:localcrit} hold, with $\hat K^\delta = \hat K_\infty$
        by (i), and the theorem applies with $L = A + B\hat K_\infty$.\qedhere
\end{enumerate}
\end{proof}

Theorem~\ref{thm:refine} also gives the closed loop measured in cells on any region made of a fixed number of cells.
For $z$ in cells, let $\Pi_M(z) = \pi^\delta(\delta z)/\delta$ be the interpolated policy of resolution
$\delta = \ell/M$, and $\Pi_\infty(z) = \sum_k \lambda^1_k(z)\,\pi_\infty(k)$ that of the limit problem.

\begin{cor}[The closed loop in cells]\label{cor:map}
Assume \hyperlink{hyp:H}{(H)}. Let $D \subset \R^d$ be a finite union of cells of side $1$ with corners in $\Z^d$, and
assume that, in the limit problem, $J_\infty(k)$ has a single element at every corner $k$ of the cells of $D$. Then
there exists $M_0$ such that, for every $M \ge M_0$ of the refinement:
\begin{enumerate}
  \item[(i)] $\Pi_M(z) = \Pi_\infty(z)$ for every $z \in D$;
  \item[(ii)] with $\delta = \ell/M$,
\[
  \sup_{z \in D}\,\Big\| \frac{1}{\delta}\, f\big(\delta z,\, \delta\,\Pi_M(z)\big) - \big(Az + B\,\Pi_\infty(z)\big) \Big\|
  \;\longrightarrow\; 0 \qquad\text{as } M \to \infty .
\]
\end{enumerate}
\end{cor}

\begin{proof}
Let $S$ be the set of corners of the cells of $D$, which is finite, and let $M_0$ be the one given by
Theorem~\ref{thm:refine} for $S$, enlarged if necessary so that $D \subseteq [-M_0,M_0]^d$.
\begin{enumerate}
  \item[(i)] Let $M \ge M_0$ and $z \in D$. Since $\lambda^\delta_{\delta k}(\delta z) = \lambda^1_k(z)$,
\[
  \Pi_M(z) = \frac{1}{\delta}\sum_k \lambda^\delta_{\delta k}(\delta z)\,\pi^\delta(\delta k)
           = \sum_k \lambda^1_k(z)\,\frac{\pi^\delta(\delta k)}{\delta} .
\]
        Only the corners of a cell containing $z$ have nonzero weight, and they are in $S$, where
        $\pi^\delta(\delta k)/\delta = \pi_\infty(k)$ by Theorem~\ref{thm:refine}. Hence $\Pi_M(z) = \Pi_\infty(z)$.
  \item[(ii)] Let $M \ge M_0$. By (i) and $f(x,u) = Ax + Bu + h(x,u)$ (Remark~\ref{rem:h}), for $z \in D$,
\[
  \frac{1}{\delta}\, f\big(\delta z,\, \delta\,\Pi_M(z)\big) - \big(Az + B\,\Pi_\infty(z)\big)
  = \frac{1}{\delta}\, h\big(\delta z,\, \delta\,\Pi_\infty(z)\big) .
\]
        Let $R_D = \max_{z \in D}\big(\|z\| + \|\Pi_\infty(z)\|\big)$, which is finite because $D$ is bounded and
        $\Pi_\infty(z)$ is a weighted average of the finitely many $\pi_\infty(k)$, $k \in S$. Given
        $\varepsilon > 0$, if $\delta R_D \le r(\varepsilon)$, then by~\eqref{eq:h},
        $\|h(\delta z, \delta\,\Pi_\infty(z))\| \le \varepsilon\,\delta\,R_D$ for every $z \in D$, so the supremum is at
        most $\varepsilon R_D$. Since $\delta \to 0$ under refinement and $\varepsilon$ is arbitrary, it tends to
        $0$.\qedhere
\end{enumerate}
\end{proof}

\noindent By (i), on $D$ the policy measured in cells stops changing, and by (ii) the closed loop measured in cells
converges uniformly to the piecewise multilinear map $z \mapsto Az + B\,\Pi_\infty(z)$, which depends on $f$ only
through $A$ and $B$. Uniform convergence of the maps on $D$ does not by itself imply that an attractor or a periodic
orbit of the limit map persists at finite resolution. It does imply that a region which the limit map sends into
itself with a margin is sent into itself at every fine resolution. For $z$ in cells, let
\[
  G_M(z) = \frac{1}{\delta}\, f\big(\delta z,\, \delta\,\Pi_M(z)\big), \qquad
  G_\infty(z) = Az + B\,\Pi_\infty(z),
\]
so that, with $z_t = x_t/\delta$, the closed loop $x_{t+1} = f(x_t, \pi^\delta(x_t))$ is $z_{t+1} = G_M(z_t)$.

\begin{cor}[Confinement in cells]\label{cor:confine}
Assume \hyperlink{hyp:H}{(H)} and let $D$ be as in Corollary~\ref{cor:map}. Let $K \subseteq D$ and $\eta > 0$ be such
that, for every $z \in K$, every $y$ with $\|y - G_\infty(z)\| \le \eta$ belongs to $K$. Then there exists $M_0$ such
that, for every $M \ge M_0$ of the refinement, $G_M(K) \subseteq K$. In particular, with $\delta = \ell/M$, every
trajectory of the closed loop $x_{t+1} = f(x_t, \pi^\delta(x_t))$ that starts in $\delta K$ stays in $\delta K$.
\end{cor}

\begin{proof}
By Corollary~\ref{cor:map}(ii) there is $M_0$, at least the one of that corollary, such that for every $M \ge M_0$
of the refinement $\|G_M(z) - G_\infty(z)\| \le \eta$ for every $z \in D$. Let $M \ge M_0$ and $z \in K$. Since
$K \subseteq D$, $\|G_M(z) - G_\infty(z)\| \le \eta$, and then $G_M(z) \in K$ by the hypothesis on $K$. Hence
$G_M(K) \subseteq K$. If $x_0 \in \delta K$, then $z_0 = x_0/\delta \in K$ and $z_{t+1} = G_M(z_t)$, so $z_t \in K$
for every $t$ by induction, that is, $x_t \in \delta K$.
\end{proof}

\noindent The hypothesis concerns only the limit problem, and the conclusion holds at every fine resolution. In
physical units the trajectory stays in $\delta K$, whose size is proportional to $\delta$. Thus, if such a $K$ exists
and $\rho(A + B\hat K_\infty) > 1$, the grid does not stabilize the equilibrium (Corollary~\ref{cor:gain}), but
refinement brings the state as close to it as desired. The margin $\eta$ is needed because at finite resolution
$G_M$ differs from $G_\infty$: errors are not compared along trajectories, where they may grow, but step by step.
The corollary says nothing about the motion inside $K$, and trajectories from the same $z_0$ at different resolutions
need not stay close.

The proof rests on the convergence of the costs of $P_M$ to those of $P_\infty$ (Lemma~\ref{lem:conv}). $P_M$
differs from $P_\infty$ in three things: the nonlinear error $e_M$ (Definition~\ref{def:PM}), the box, outside which a
penalty is paid (Lemma~\ref{lem:costs}), and the finite list of actions. For fixed $k$ and $v$, all three disappear
under refinement: $e_M(k,v) \to 0$ because $f$ is differentiable at the origin, the boundary moves away, and the list
of actions grows until it contains $v$. This is not enough for the costs to converge, because the cost of an action
depends on the whole trajectory that follows, and the convergence is pointwise, not uniform. At a fixed physical point
$x$, with a fixed physical action $u$, the error measured in cells, $h(x,u)/\delta$, grows under refinement, and near
the boundary the penalty is paid. Thus $P_M$ resembles $P_\infty$ a few cells from the origin, but not at a fixed
physical distance, which in cells is ever farther away.

One has to show that this part of the trajectory weighs little. Lemma~\ref{lem:chain} constructs a policy that does
not move away more than a fixed multiple of the initial distance, so the optimal cost from $k$ is at most of order
$\|k\|^2$ (Lemma~\ref{lem:ceiling}), and since $Q \succ 0$, the optimal policy does not move far either. It is then
enough to look at a fixed number $N$ of steps, which visit finitely many points, with a tail of at most $\gamma^N$
times the ceiling, and at each point only finitely many actions can be optimal (Lemma~\ref{lem:cand}). About $f$, the
argument uses only \hyperlink{hyp:H}{(H$_f$)}, so dynamic programming on $f$ and on its linearization tend to the same
limit problem.

$P_\infty$ keeps the grid, because measured in cells the cell always has side $1$. One cell from the origin, the
value, the cost difference between neighboring actions, and the error of interpolating the value are all of order
$\delta^2$, so the interpolation error, compared with the cost difference that decides the action, does not become
small under refinement (Lemma~\ref{lem:cells}~(i)). In $P_\infty$ the action is still rounded to a multiple of $\kappa$
and the value of the successor is interpolated, whereas the LQR evaluates the value exactly on all of $\R^d$. That is
why the axis gain of $P_\infty$ need not be that of the LQR.

\section{Convergence to the Limit Problem}\label{sec:lemmas}

This section contains the lemmas used in the proof of Theorem~\ref{thm:refine}, with their proofs.
Lemmas~\ref{lem:cells}, \ref{lem:chain}, and~\ref{lem:conv} carry the argument: measured in cells, the problem does
not change scale under refinement; a stabilizing gain rounded to the action grid keeps the state within a fixed
multiple of its initial distance; and the costs of $P_M$ converge to those of $P_\infty$. The two bounds behind
Lemma~\ref{lem:conv} are in Appendix~\ref{app:bounds}.

The actions of $P_M$, $\kappa\{-n,\dots,n\}^m$, form the \emph{list}, and those of $P_\infty$ are all of $\kappa\Z^m$.
With the norm $\|\cdot\|$, the box of $P_M$ is $\X = \{k : \|k\| \le M\}$. Lemma~\ref{lem:cells}~(ii) uses (H$_f$);
Lemmas~\ref{lem:chain}--\ref{lem:cand} and~\ref{lem:lower} use (H$_f$) and (H$_s$); Lemmas~\ref{lem:conv}
and~\ref{lem:upper} use \hyperlink{hyp:H}{(H)}; the others use no part of \hyperlink{hyp:H}{(H)}.

\begin{lem}\label{lem:cells}
Let $P_M$ be the problem in cells of Definition~\ref{def:PM}. Then:
\begin{enumerate}
  \item[(i)] $V^\delta(\delta k) = \delta^2 V_M(k)$, $J^\delta(\delta k) = \delta\, J_M(k)$,
        $\pi^\delta(\delta k) = \delta\,\pi_M(k)$, and $\hat K^\delta = \hat K_M$;
  \item[(ii)] for every $\varepsilon > 0$,
\begin{equation}\label{eq:eM}
  \|e_M(k,v)\| \le \varepsilon\,\big(\|k\| + \|v\|\big) \qquad\text{if } \delta\,\big(\|k\| + \|v\|\big) \le r(\varepsilon),
\end{equation}
        and in particular $e_M(k,v) \to 0$ as $M \to \infty$, for each fixed $k$ and $v$;
  \item[(iii)] under refinement, $M \to \infty$ and $n/M \to \bar u/(\kappa\ell)$.
\end{enumerate}
\end{lem}

\begin{proof}
The identity $f(\delta k,\delta v)/\delta = Ak + Bv + h(\delta k,\delta v)/\delta$ is $f = Ax + Bu + h$ evaluated at
$x = \delta k$, $u = \delta v$, and divided by $\delta$.

\emph{(i) Scaling.} In cells, $\xi = \delta k$ with $k \in \{-M,\dots,M\}^d$, and $u = \delta v$ with
$v \in \kappa\{-n,\dots,n\}^m$. Then
\begin{enumerate}
  \item[1.] $\eta(\delta k, \delta v) = f(\delta k,\delta v) = \delta\,\eta_M(k,v)$, by the definition of $\eta_M$;
  \item[2.] $\lambda^\delta_{\delta k'}(\delta y) = \lambda^1_{k'}(y)$, because in each factor
        $|\delta y_i - \delta k'_i|/\delta = |y_i - k'_i|$;
  \item[3.] $\delta y \in \X^\delta$ if and only if $y \in [-M,M]^d$;
  \item[4.] $r^\delta(\delta k, \delta v) = \bar c^\delta - \delta^2 k^\top Q k - \delta^2 v^\top R v = \delta^2\, r_M(k,v)$.
\end{enumerate}
Let $W(\delta k) = \delta^2 V_M(k)$. With these four identities, each term of $G_W$ (Definition~\ref{def:mdp}) is
$\delta^2$ times the corresponding term of $P_M$,
\[
  G_W(\delta k, \delta v) = \delta^2\Big(r_M(k,v) + \gamma\,\one\big[\eta_M(k,v) \in [-M,M]^d\big]
  \sum_{k'} \lambda^1_{k'}(\eta_M(k,v))\,V_M(k')\Big),
\]
and the parenthesis is the value of choosing $v$ at $k$ in $P_M$. Its maximum over the actions is $V_M(k)$, because
$V_M$ is the fixed point of $P_M$, so $\F^\delta[W](\delta k) = \delta^2 V_M(k) = W(\delta k)$. Thus $W$ is a fixed
point of $\F^\delta$ and, by Lemma~\ref{lem:contraction}, $W = V^\delta$, that is, $V^\delta(\delta k) = \delta^2 V_M(k)$.

With $W = V^\delta$, the same identity says that $u = \delta v$ is optimal at $\delta k$ if and only if $v$ is optimal
at $k$, so $J^\delta(\delta k) = \delta\, J_M(k)$. The tie-breaking of Definition~\ref{def:tiebreak} does not change
under multiplication by $\delta > 0$, because norms and order are preserved and $s(\delta k) = s(k)$. Hence
$\pi^\delta(\delta k) = \delta\,\pi_M(k)$, and column $i$ of $\hat K^\delta$ is $\pi^\delta(\delta e_i)/\delta = \pi_M(e_i)$.

\emph{(ii) The error.} The bound~\eqref{eq:eM} is~\eqref{eq:h} with $x = \delta k$ and $u = \delta v$, divided by
$\delta$. If $\delta(\|k\| + \|v\|) \le r(\varepsilon)$, then $\|h(\delta k,\delta v)\| \le \varepsilon\,\delta(\|k\| + \|v\|)$.
For fixed $k$ and $v$, $\delta(\|k\| + \|v\|) = \ell(\|k\| + \|v\|)/M$ tends to zero. So, given $\varepsilon > 0$ and
its $r(\varepsilon) > 0$ from~\eqref{eq:h}, there is an $M_\varepsilon$ such that $\delta(\|k\| + \|v\|) \le r(\varepsilon)$
for every $M \ge M_\varepsilon$, and by~\eqref{eq:h}, $\|e_M(k,v)\| = \|h(\delta k,\delta v)\|/\delta \le
\varepsilon(\|k\| + \|v\|)$ for every $M \ge M_\varepsilon$. Since $\varepsilon$ is arbitrary and $\|k\| + \|v\|$ is
fixed, $e_M(k,v) \to 0$.

\emph{(iii)} $M = \ell/\delta$ grows, and $n$ is the integer closest to $\bar u/(\kappa\delta) = \bar u M/(\kappa\ell)$,
so $n/M \to \bar u/(\kappa\ell)$.
\end{proof}

\begin{lem}\label{lem:costs}
\leavevmode
\begin{enumerate}[itemsep=3pt]
  \item[(i)] $U_M(k)$ is the minimum expected discounted cost from $k$ in $P_M$ if leaving the box costs $E_M$.
  \item[(ii)] $U_M(k) = \min_v H_M(k,v)$ and $U_\infty(k) = \inf_u H_\infty(k,u)$, and the optimal actions of $P_M$ and
        of $P_\infty$ at $k$ are the minimizers of $H_M(k,\cdot)$ and $H_\infty(k,\cdot)$.
  \item[(iii)] $U_M, U_\infty \ge 0$ and $H_M(k,v), H_\infty(k,v) \ge c(k,v)$.
\end{enumerate}
\end{lem}

\begin{proof}
\leavevmode
\begin{enumerate}
  \item[(i)] For a trajectory of $P_M$, let $c_t = c(k_t,v_t)$, and let $T$ be the number of steps played before
leaving the box ($T = \infty$ if it does not leave). The reward collected is
\[
  \sum_{t=0}^{T-1}\gamma^t(\bar c_M - c_t) =
  \begin{cases}
    E_M - \sum_{t=0}^{\infty}\gamma^t c_t & \text{if it does not leave},\\[2pt]
    E_M - \gamma^T E_M - \sum_{t=0}^{T-1}\gamma^t c_t & \text{if it leaves},
  \end{cases}
\]
because $\sum_{t=0}^{\infty}\gamma^t = 1/(1-\gamma)$ and
$\sum_{t=0}^{T-1}\gamma^t = \sum_{t=0}^{\infty}\gamma^t - \sum_{t=T}^{\infty}\gamma^t = (1-\gamma^T)/(1-\gamma)$.
In both cases the reward is $E_M$ minus the cost $\sum_{t=0}^{T-1}\gamma^t c_t + \gamma^T E_M$. If the trajectory
leaves the box, it pays an extra penalty $\gamma^T E_M$. If it does not, $T = \infty$ and there is no penalty. For a
policy $\sigma$ from $k$, taking expectations, $\mathbb E^\sigma[\text{reward}] = E_M - \mathbb E^\sigma[\text{cost}]$.
Since $V_M(k) = \max_\sigma \mathbb E^\sigma[\text{reward}]$~\citep{bertsekas2012dynamic}, we get
$U_M(k) = E_M - V_M(k) = \min_\sigma \mathbb E^\sigma[\text{cost}]$.
  \item[(ii)] Substituting $V_M = E_M - U_M$ in the value $G_{V_M}(k,v)$ of choosing $v$ at $k$ in $P_M$, and using that
the weights $\lambda^1_{k'}(\eta)$ add up to $1$ and that $E_M - \bar c_M = \gamma E_M$, gives $H_M = E_M - G_{V_M}$.
So minimizing $H_M(k,\cdot)$ is maximizing $G_{V_M}(k,\cdot)$, and $\min_v H_M(k,v) = E_M - V_M(k) = U_M(k)$ because
$V_M$ is a fixed point. For $P_\infty$, since the costs are nonnegative, both statements
are in~\citet[Section~4.1]{bertsekas2012dynamic}. Moreover, in both problems a policy is optimal if and only if it
chooses an optimal action at every $k$. For $P_M$ this is the usual result for discounted problems with finitely many
states~\citep{bertsekas2012dynamic}, and for $P_\infty$ it holds because the costs are
nonnegative~\citep[Section~4.1]{bertsekas2012dynamic}.
  \item[(iii)] The stage costs and the penalty are nonnegative, so, by (i) and by Definition~\ref{def:limit},
$U_M, U_\infty \ge 0$, and $H \ge c$ because what is added to $c$ is nonnegative.\qedhere
\end{enumerate}
\end{proof}

\begin{lem}\label{lem:symlim}
$U_\infty(-k) = U_\infty(k)$ and $H_\infty(-k,-u) = H_\infty(k,u)$ for every $k$ and $u$. In particular
$J_\infty(-k) = -J_\infty(k)$.
\end{lem}

\begin{proof}
$P_\infty$ is linear and has no box, and it has three symmetries: $c(-k,-u) = c(k,u)$, the successor of $(-k,-u)$ is
$-(Ak + Bu)$, and $\lambda^1_{-k'}(-y) = \lambda^1_{k'}(y)$. Given a policy $\sigma$, the policy
$\sigma'(k) = -\sigma(-k)$ from $-k$ follows the trajectories of $\sigma$ from $k$ with their sign changed, with the
same probabilities and the same costs. Hence $U_\infty(-k) \le U_\infty(k)$, and exchanging $k$ and $-k$ gives the
equality. Changing $k'$ to $-k'$ in the sum that defines $H_\infty$,
\begin{align*}
  H_\infty(-k,-u) &= c(k,u) + \gamma\sum_{k'}\lambda^1_{-k'}\big(-(Ak + Bu)\big)\,U_\infty(-k')\\
                  &= c(k,u) + \gamma\sum_{k'}\lambda^1_{k'}(Ak + Bu)\,U_\infty(k') = H_\infty(k,u).
\end{align*}
So $u$ minimizes $H_\infty(k,\cdot)$ if and only if $-u$ minimizes $H_\infty(-k,\cdot)$.
\end{proof}

\noindent $P_M$ need not have this symmetry. The antisymmetry of the table at $\pm\delta e_i$ comes from the limit.

\begin{lem}\label{lem:chain}
Let $K$ be such that $\rho(A + BK) < 1$, which exists because $(A,B)$ is stabilizable, and let $\mu(k)$ be the point
of $\kappa\Z^m$ closest to $Kk$, coordinate by coordinate. There are constants $C$ and $C_w$ such that:
\begin{enumerate}
  \item[(a)] in $P_\infty$ under $\mu$, from any $k_0$ and for any outcome of the jumps, for every $t$,
\[
  \|k_t\| \le C\|k_0\| + C_w,\qquad \|\eta_t\| \le C\|k_0\| + C_w,\qquad
  \|\mu(k_t)\| \le \|K\|(C\|k_0\| + C_w) + \kappa/2,
\]
with $\eta_t = Ak_t + B\mu(k_t)$;
  \item[(b)] for each $k_0$ there is an $M_1(k_0)$ such that, if $M \ge M_1(k_0)$, the three bounds of (a) hold in $P_M$
        under $\mu$ from $k_0$, with $\eta_t = \eta_M(k_t,\mu(k_t))$, and moreover each $\eta_t$ lies in the box and each
        $\mu(k_t)$ in the list.
\end{enumerate}
\end{lem}

\begin{proof}
\emph{A norm in which $A + BK$ contracts.} Let $L = A + BK$. Since $\rho(L) < 1$, there are $C \ge 1$ and $\varrho < 1$
with $\|L^t\| \le C\varrho^t$ for every $t$. Let $\|x\|_* = \sup_{t \ge 0} \varrho^{-t}\|L^tx\|$. It is a norm, and with
$t = 0$ and the bound on $\|L^t\|$,
\[
  \|x\| \le \|x\|_* \le C\|x\|,\qquad
  \|Lx\|_* = \sup_{t \ge 0}\varrho^{-t}\|L^{t+1}x\| = \varrho\,\sup_{t \ge 0}\varrho^{-(t+1)}\|L^{t+1}x\| \le \varrho\,\|x\|_* .
\]

\emph{The recursion.} Under $\mu$, from $k_t$ the chain goes to $\eta_t$, and $k_{t+1}$ is one of the corners of the
cell containing $\eta_t$, drawn with probability $\lambda^1_{k_{t+1}}(\eta_t)$. In $P_M$,
$\eta_t = \eta_M(k_t,\mu(k_t)) = Ak_t + B\mu(k_t) + e_t$, with $e_t = e_M(k_t,\mu(k_t))$. In $P_\infty$ it is the same
with $e_t = 0$. Adding and subtracting $BKk_t$,
\begin{align*}
  \eta_t   &= (A + BK)\,k_t + B\big(\mu(k_t) - Kk_t\big) + e_t = Lk_t + B\big(\mu(k_t) - Kk_t\big) + e_t,\\
  k_{t+1} &= \eta_t + \big(k_{t+1} - \eta_t\big).
\end{align*}
The term $B(\mu(k_t) - Kk_t)$ is the rounding of the action, of norm at most $\|B\|\kappa/2$. The last one is the jump,
and since the cell has side $1$, $\|k_{t+1} - \eta_t\| \le 1$. Also, $\|\mu(k_t)\| \le \|K\|\,\|k_t\| + \kappa/2$.

\emph{The nonlinear error is a small fraction of the distance.} Let
$\varepsilon = \min\big(1,\,(1-\varrho)/(2C(1 + \|K\|))\big)$. Since $\|\mu(k_t)\| \le \|K\|\,\|k_t\| + \kappa/2$,
\[
  \|k_t\| + \|\mu(k_t)\| \le (1 + \|K\|)\,\|k_t\| + \kappa/2 .
\]
If $\delta\big((1 + \|K\|)\|k_t\| + \kappa/2\big) \le r(\varepsilon)$, then $\delta(\|k_t\| + \|\mu(k_t)\|) \le r(\varepsilon)$,
and by the bound~\eqref{eq:eM} of Lemma~\ref{lem:cells} and $\varepsilon \le 1$,
\[
  \|e_t\| \le \varepsilon\big(\|k_t\| + \|\mu(k_t)\|\big) \le \varepsilon\big((1 + \|K\|)\,\|k_t\| + \kappa/2\big)
          \le \varepsilon(1 + \|K\|)\,\|k_t\| + \kappa/2 .
\]

\emph{One step.} Let $W = \|B\|\kappa/2 + \kappa/2 + 1$ and $\theta = (1 + \varrho)/2 < 1$. If the bound on $e_t$ holds,
then, using $\|Lk_t\|_* \le \varrho\|k_t\|_*$, $\|y\|_* \le C\|y\|$, $\|k_t\| \le \|k_t\|_*$, and the choice of
$\varepsilon$, which gives $C\varepsilon(1 + \|K\|) \le (1-\varrho)/2$,
\begin{align*}
  \|\eta_t\|_* &\le \varrho\|k_t\|_* + C\big(\|B\|\kappa/2 + \kappa/2\big) + C\varepsilon(1 + \|K\|)\,\|k_t\|_*
               \le \theta\,\|k_t\|_* + C(W - 1),\\
  \|k_{t+1}\|_* &\le \|\eta_t\|_* + C \le \theta\,\|k_t\|_* + CW .
\end{align*}

\emph{Unrolling.} If the step holds at times $0, \dots, t-1$,
\begin{align*}
  \|k_1\|_* &\le \theta\|k_0\|_* + CW,\\
  \|k_2\|_* &\le \theta\|k_1\|_* + CW \le \theta^2\|k_0\|_* + CW(1 + \theta),\\
  &\;\;\vdots\\[-4pt]
  \|k_t\|_* &\le \theta^t\|k_0\|_* + CW(1 + \theta + \dots + \theta^{t-1}) \le C\|k_0\| + \frac{CW}{1-\theta},
\end{align*}
using $\theta^t \le 1$, $\|k_0\|_* \le C\|k_0\|$, and $1 + \theta + \dots + \theta^{t-1} \le 1/(1-\theta)$. Let
$C_w = CW/(1-\theta) = 2CW/(1-\varrho)$. Then $\|k_t\| \le \|k_t\|_* \le C\|k_0\| + C_w$, and by the step,
$\|\eta_t\| \le \|\eta_t\|_* \le \theta\|k_t\|_* + CW \le C\|k_0\| + C_w$, which is the same computation one step
further. Since $\mu(k_t)$ is at most $\kappa/2$ away from $Kk_t$, $\|\mu(k_t)\| \le \|K\|(C\|k_0\| + C_w) + \kappa/2$.

\emph{(a)} In $P_\infty$, $e_t = 0$ satisfies the bound on $e_t$, so the step always holds. Hence the three bounds hold
for every $t$, from any $k_0$, and for any outcome of the jumps.

\emph{(b)} In $P_M$ the bound on $e_t$ does not always hold. It holds if
$\delta\big((1 + \|K\|)\|k_t\| + \kappa/2\big) \le r(\varepsilon)$, that is, while the trajectory stays close to the
origin in physical distance, and $M_1(k_0)$ is chosen so that it does. Let $M_1(k_0)$ be the smallest $M$ such that,
with $\delta = \ell/M$ and $n = n(M)$ as in Lemma~\ref{lem:cells},
\begin{gather*}
  \delta\big((1 + \|K\|)(C\|k_0\| + C_w) + \kappa/2\big) \le r(\varepsilon),\\
  M \ge C\|k_0\| + C_w,\qquad n\kappa \ge \|K\|(C\|k_0\| + C_w) + \kappa/2 .
\end{gather*}
It exists because under refinement $\delta \to 0$ and $M, n \to \infty$, and the three conditions keep holding for
larger $M$, because $\delta$ decreases and $n$ does not decrease with $M$. Let $M \ge M_1(k_0)$. We prove by induction
on $t$ that, in $P_M$ under $\mu$ from $k_0$, the step holds at time $t$ and $\eta_t$ lies in the box. If it holds at
$0, \dots, t-1$, by the unrolling $\|k_t\| \le C\|k_0\| + C_w$. The third condition then gives
$\|\mu(k_t)\| \le n\kappa$, so $\mu(k_t)$ is in the list. The first gives
$\delta((1 + \|K\|)\|k_t\| + \kappa/2) \le r(\varepsilon)$, so the bound on $e_t$ holds and the step holds at $t$. By
the second, $\|\eta_t\| \le C\|k_0\| + C_w \le M$, so $\eta_t$ lies in the box and $k_{t+1}$ is a state of $P_M$. This
proves (b), with the same constants.
\end{proof}

\begin{lem}\label{lem:ceiling}
There is a constant $\beta$ such that, with $b(k) = \beta\,(1 + \|k\|^2)$, the discounted cost of $\mu$ from any $k_0$
is at most $b(k_0)$ in $P_\infty$, and also in $P_M$ if $M \ge M_1(k_0)$. Consequently, $U_\infty \le b$, and
$U_M(k) \le b(k)$ for $M \ge M_1(k)$.
\end{lem}

\begin{proof}
By Lemma~\ref{lem:chain}, the states and the actions $u_t = \mu(k_t)$ satisfy $\|k_t\| \le C\|k_0\| + C_w$ and
$\|u_t\| \le \|K\|C\|k_0\| + \|K\|C_w + \kappa/2$, in $P_\infty$ always and in $P_M$ if $M \ge M_1(k_0)$. Let
$\bar q = \sum_{ij}|Q_{ij}|$ and $\bar r = \sum_{ij}|R_{ij}|$. Since each $|k_i| \le \|k\|$,
$k^\top Qk = \sum_{ij} Q_{ij}k_ik_j \le \bar q\,\|k\|^2$, and likewise $u^\top Ru \le \bar r\,\|u\|^2$. Using
$(x + y)^2 \le 2x^2 + 2y^2$,
\begin{align*}
  k_t^\top Q k_t &\le \bar q\,(C\|k_0\| + C_w)^2 \le 2\bar qC^2\|k_0\|^2 + 2\bar qC_w^2,\\
  u_t^\top R u_t &\le \bar r\,(\|K\|C\|k_0\| + \|K\|C_w + \kappa/2)^2
                  \le 2\bar r\|K\|^2C^2\|k_0\|^2 + 2\bar r\,(\|K\|C_w + \kappa/2)^2.
\end{align*}
Adding, $c(k_t,u_t) \le a\|k_0\|^2 + e \le D\,(1 + \|k_0\|^2)$, with
\[
  a = 2C^2\big(\bar q + \bar r\|K\|^2\big),\qquad e = 2\bar qC_w^2 + 2\bar r\,(\|K\|C_w + \kappa/2)^2,\qquad
  D = \max(a,e),
\]
which do not depend on $k_0$, on $t$, or on $M$. Adding with discount, the cost of $\mu$ from $k_0$ is at most
$D(1 + \|k_0\|^2)(1 + \gamma + \gamma^2 + \cdots) = D(1 + \|k_0\|^2)/(1-\gamma)$, which is $b(k_0)$ with
$\beta = D/(1-\gamma)$. In $P_M$ with $M \ge M_1(k_0)$, $\mu$ does not leave the box, so it pays no penalty, and it uses
actions of the list, so it is a policy of $P_M$. Since $U_\infty$ and $U_M$ are minima over the policies
(Lemma~\ref{lem:costs}), $U_\infty(k_0) \le b(k_0)$, and $U_M(k_0) \le b(k_0)$ if $M \ge M_1(k_0)$.
\end{proof}

\begin{lem}\label{lem:cand}
Let $F(k) = \{u \in \kappa\Z^m : u^\top R u \le b(k)\}$, with $b$ the ceiling of Lemma~\ref{lem:ceiling}. $F(k)$ is
finite because $R \succ 0$. The optimal actions of $P_\infty$ at $k$ lie in $F(k)$, and so do those of $P_M$ if
$M \ge M_1(k)$. Moreover, the minimum over $u$ of $H_\infty(k,u)$ is attained, and so is that of $H_M(k,u)$ if
$M \ge M_1(k)$.
\end{lem}

\begin{proof}
Let $H = H_\infty$, or $H = H_M$ with $M \ge M_1(k)$. Choosing $\mu(k)$ at $k$ and continuing with $\mu$ costs at most
$b(k)$ (Lemma~\ref{lem:ceiling}). Choosing $\mu(k)$ and continuing optimally costs at most that, so
$H(k,\mu(k)) \le b(k)$, and $\mu(k) \in F(k)$ because $\mu(k)^\top R\,\mu(k) \le H(k,\mu(k))$. An action with
$u^\top R u > b(k)$ satisfies
\begin{align*}
  H(k,u) &\ge c(k,u) && \text{(the future costs $\ge 0$, Lemma~\ref{lem:costs})}\\
         &= k^\top Q k + u^\top R u\\
         &\ge u^\top R u && \text{($k^\top Q k \ge 0$)}\\
         &> b(k) && \text{(assumption on $u$)}\\
         &\ge H(k,\mu(k)) && \text{(ceiling of Lemma~\ref{lem:ceiling})},
\end{align*}
that is, $H(k,u) > H(k,\mu(k))$, so $u$ is not optimal.

It remains to see that the minimum is attained. $F(k)$ is finite and nonempty, because it contains $\mu(k)$, so
$h = \min_{u \in F(k)} H(k,u)$ exists and $h \le H(k,\mu(k))$. Every $u$ outside $F(k)$ satisfies, by the chain above,
$H(k,u) > H(k,\mu(k)) \ge h$. Then $h \le H(k,u)$ for every action $u$ of the problem, so the infimum over all actions
is $h$, and an action of $F(k)$ attains it.
\end{proof}

\begin{lem}\label{lem:conv}
As $M \to \infty$, $U_M(k)$ tends to $U_\infty(k)$ for every $k$, and $H_M(k,u)$ tends to $H_\infty(k,u)$ for every
$k$ and every action $u$.
\end{lem}

\begin{proof}
By Lemmas~\ref{lem:upper} and~\ref{lem:lower} of Appendix~\ref{app:bounds}, $U_M \to U_\infty$ pointwise. Fix $k$ and $u$. For large $M$, $u$ is in
the list, because $n$ grows with $M$, and $\eta_M(k,u)$ is at distance at most $1$ from $Ak + Bu$
(Lemma~\ref{lem:cells}) and in the box, because $M$ grows. Then
$H_M(k,u) = c(k,u) + \gamma\sum_{k'}\lambda^1_{k'}(\eta_M(k,u))\,U_M(k')$, a sum over the fixed finite set of the $k'$
at distance at most $2$ from $Ak + Bu$, with weights that tend to $\lambda^1_{k'}(Ak + Bu)$ and costs that tend to
$U_\infty(k')$. The limit is $H_\infty(k,u)$.
\end{proof}

{\emergencystretch=1.5em
% English version of sec6_es/00_setup.tex, translated on 2026-12-02. The Spanish file is the reference text.
% Opening of Section 6 and description of the double pendulum.
\section{Numerical Experiments on Two Underactuated Systems}\label{sec:experiments}

The experiments use two underactuated systems with a single actuator: a double pendulum and a double pendulum on a
cart. In both, the control problem is solved by policy iteration on an RTX 3090 GPU. The double pendulum ($d = 4$)
can be refined far enough to observe the plateau predicted by Corollary~\ref{cor:gain}, and it is used to test the
predictions of Theorem~\ref{thm:refine} and to separate the causes of the difference with the LQR. The double
pendulum on a cart ($d = 6$) lies outside its assumptions and illustrates Theorem~\ref{thm:localcrit}. Code and a
video of one episode of each system, with dynamic programming alone and with the switch to the LQR, are at
\url{https://github.com/nicoRomeroCuruchet/l4dc2027-grid-dp-experiments}.

\subsection{Double Pendulum}\label{sec:dpend}

The system is a double pendulum with a torque $u$ at the base joint, masses of $0.1$ at the ends of two rods of length
$0.5$, and Euler steps of $0.02$. The state is $x = (\theta_1, \omega_1, \theta_2, \omega_2)$, with the angles measured
from the vertical, and at $x = 0$ both pendulums are up. $A$ has two eigenvalues outside the unit circle, $1.16$ and
$1.07$. The box is $|\theta_i| \le \ell$, $|\omega_i| \le 15\ell/\pi$, with $\ell = 0.4$ and $\ell = 0.8$, and $M$
goes from $5$ to $55$. The cost is $Q = \operatorname{diag}(1, 0.1, 1, 0.1)$, $R = 0.01$, $\gamma = 0.99$. We call
$K^*$ the gain of the discounted LQR of the linearization, with the convention $u = K^* x$. For this system
$K^* = (0.94, 1.77, 14.20, 3.16)$, and the equations that define it are in Section~\ref{sec:abcd}.
The action step is set relative to the cell. Let $\bar u = \sum_i |K^*_i|\,\delta_i$ be the largest action that the
gain $K^*$ applies at the corners of the cell of the origin, where $\delta_i$ is the side of the cell in coordinate
$i$ ($\delta$ in the angles and $15\delta/\pi$ in the velocities). The action step is $q\,\bar u$, so that $1/q$ is
the number of steps that fit in $\bar u$: five with $q = 0.2$, two with $q = 0.5$. Under refinement $\bar u$ shrinks
as $\delta$, and that is why $\kappa = q\,\bar u/\delta$ depends neither on $M$ nor on $\ell$.
We simulate the closed loop for $4000$ steps from $512$ states less than $3$ cells from the origin.

% English version of sec6_es/01_linealizacion.tex, translated on 2026-12-02. The Spanish file is the reference text
% and carries the notes on where each number comes from.
% Experiment 1 of Juan's plan (experimentos.tex, Section 1): the same discretized problem with f and with Ax + Bu.
\subsubsection{Nonlinear and Linearized Dynamics}\label{sec:linnl}

The proof of Theorem~\ref{thm:refine} uses $f$ only through \hyperlink{hyp:H}{(H$_f$)}, so dynamic programming on $f$
and on its linearization tend to the same limit problem. We solve both problems for the double pendulum with
$\ell = 0.4$: one with $x_{t+1} = f(x_t, u_t)$ and one with $x_{t+1} = A x_t + B u_t$, with the same box, the same
treatment of the boundary, the same actions, and the same code. With the linearized dynamics $h = 0$
(Remark~\ref{rem:h}), and the problem in cells differs from $P_\infty$ only in the box and in the maximum action.
Both were solved at every $M$ from $5$ to $55$, with $q = 0.2$, $0.3$ and $0.5$. Table~\ref{tab:linnl} gives, for
$q = 0.2$, the two axis gains, $\hat K^{\mathrm{NL}}_M$ and $\hat K^{\mathrm{LIN}}_M$, and the spectral radii
$\rho(A + B\hat K_M)$.

\begin{table}[H]
\centering
\small
\renewcommand{\arraystretch}{0.9}
\begin{tabular}{ccccc}
\toprule
 & \multicolumn{2}{c}{nonlinear} & \multicolumn{2}{c}{linearized} \\
\cmidrule(lr){2-3}\cmidrule(lr){4-5}
$M$ & $\hat K^{\mathrm{NL}}_M/\kappa$ & $\rho$ & $\hat K^{\mathrm{LIN}}_M/\kappa$ & $\rho$ \\
\midrule
$5$ & $(\boldsymbol{-4}, -1, 3, 1)$ & $1.21$ & $(\boldsymbol{-3}, -1, 3, 1)$ & $1.28$ \\
$6$ & $(-4, -1, \boldsymbol{4}, 1)$ & $1.14$ & $(-4, -1, \boldsymbol{3}, 1)$ & $1.21$ \\
$7$ & $(-4, 1, \boldsymbol{4}, 1)$ & $1.40$ & $(-4, 1, \boldsymbol{3}, 1)$ & $1.36$ \\
$8$ & $(-4, 1, \boldsymbol{4}, 1)$ & $1.40$ & $(-4, 1, \boldsymbol{3}, 1)$ & $1.36$ \\
$9$ & $(-4, 1, 7, 1)$ & $1.53$ & $(-4, 1, 7, 1)$ & $1.53$ \\
$10$ & $(-4, \boldsymbol{-1}, \boldsymbol{7}, 1)$ & $1.05$ & $(-4, \boldsymbol{1}, \boldsymbol{3}, 1)$ & $1.36$ \\
$11$ & $(\boldsymbol{-4}, 1, \boldsymbol{7}, 1)$ & $1.53$ & $(\boldsymbol{-3}, 1, \boldsymbol{3}, 1)$ & $1.32$ \\
$12$ & $(\boldsymbol{-4}, 1, 3, 1)$ & $1.36$ & $(\boldsymbol{-3}, 1, 3, 1)$ & $1.32$ \\
$13$ & $(\boldsymbol{-4}, 1, 3, 1)$ & $1.36$ & $(\boldsymbol{-3}, 1, 3, 1)$ & $1.32$ \\
$14$ & $(\boldsymbol{-4}, \boldsymbol{-1}, 3, 1)$ & $1.21$ & $(\boldsymbol{-3}, \boldsymbol{1}, 3, 1)$ & $1.32$ \\
\midrule
$15$ to $55$ & $(-3, -1, 3, 1)$ & $1.28$ & $(-3, -1, 3, 1)$ & $1.28$ \\
\bottomrule
\end{tabular}
\caption{Double pendulum, $q = 0.2$, $\ell = 0.4$. Axis gain in multiples of $\kappa$ and spectral radius
$\rho(A + B\hat K_M)$ for dynamic programming on the nonlinear dynamics and on its linearization. The components in
which the two gains differ are in bold. The last row holds for each of the $41$ resolutions from $M = 15$ to
$M = 55$.}
\label{tab:linnl}
\end{table}

With $q = 0.2$, below $M = 15$ the two gains differ at nine of the ten resolutions, and they are equal only at
$M = 9$. At the $41$ resolutions from $M = 15$ to $M = 55$ they are equal, $\hat K_M/\kappa = (-3, -1, 3, 1)$ with
$\rho = 1.28$. Theorem~\ref{thm:refine} predicts this agreement when the optimal actions of the limit problem are
unique. Those resolutions are evidence of that behavior, not a proof. Neither of the two problems is $P_\infty$,
because both have a box and a maximum action, so they do not prove that the common gain is $\hat K_\infty$, nor that
those actions are unique.

The gain of the linearized problem also changes below $M = 15$, where it takes five different values, although
$h = 0$. On coarse grids the box and the maximum action are enough to move the axis gain, so the changes of the gain
of the nonlinear problem are not all due to the nonlinear terms.

Table~\ref{tab:linnl_q} gives the same comparison for $q = 0.3$ and $q = 0.5$, and Table~\ref{tab:dpend_q}
summarizes it for the three action steps. In each case the two gains are equal at every $M$ from the reported one up
to $55$. Over the $51$ resolutions they differ at $9$, $3$ and $5$ of them for $q = 0.2$, $0.3$ and $0.5$. We call
the common gain $\hat K_{\mathrm{obs}}$. The same caveat applies. Corollary~\ref{cor:gain} predicts that it eventually
equals $\hat K_\infty$, but these computations do not prove it.

\begin{table}[H]
\centering
\small
\renewcommand{\arraystretch}{0.9}
\begin{tabular}{cccccc}
\toprule
 & & \multicolumn{2}{c}{nonlinear} & \multicolumn{2}{c}{linearized} \\
\cmidrule(lr){3-4}\cmidrule(lr){5-6}
$q$ & $M$ & $\hat K^{\mathrm{NL}}_M/\kappa$ & $\rho$ & $\hat K^{\mathrm{LIN}}_M/\kappa$ & $\rho$ \\
\midrule
$0.3$ & $5$--$6$ & $(-2, -1, 2, 1)$ & $2.69$ & $(-2, -1, 2, 1)$ & $2.69$ \\
      & $7$ & $(-2, \boldsymbol{1}, 2, 1)$ & $1.32$ & $(-2, \boldsymbol{-1}, 2, 1)$ & $2.69$ \\
      & $8$--$10$ & $(-2, 1, 2, 1)$ & $1.32$ & $(-2, 1, 2, 1)$ & $1.32$ \\
      & $11$ & $(-2, \boldsymbol{1}, 2, \boldsymbol{1})$ & $1.32$ & $(-2, \boldsymbol{5}, 2, \boldsymbol{5})$ & $1.35$ \\
      & $12$ & $(-2, 1, 2, \boldsymbol{1})$ & $1.32$ & $(-2, 1, 2, \boldsymbol{6})$ & $8.65$ \\
      & $13$ to $55$ & $(-2, 1, 2, 1)$ & $1.32$ & $(-2, 1, 2, 1)$ & $1.32$ \\
\midrule
$0.5$ & $5$ & $(-1, -1, 1, 1)$ & $5.39$ & $(-1, -1, 1, 1)$ & $5.39$ \\
      & $6$ & $(-1, \boldsymbol{-1}, 1, 1)$ & $5.39$ & $(-1, \boldsymbol{0}, 1, 1)$ & $2.05$ \\
      & $7$ & $(-1, \boldsymbol{1}, 1, 1)$ & $1.28$ & $(-1, \boldsymbol{0}, 1, 1)$ & $2.05$ \\
      & $8$--$10$ & $(-1, 0, 1, 1)$ & $2.05$ & $(-1, 0, 1, 1)$ & $2.05$ \\
      & $11$ & $(-1, 0, 1, 3)$ & $8.66$ & $(-1, 0, 1, 3)$ & $8.66$ \\
      & $12$ & $(-1, 0, 1, \boldsymbol{1})$ & $2.05$ & $(-1, 0, 1, \boldsymbol{3})$ & $8.66$ \\
      & $13$ & $(-1, \boldsymbol{1}, 1, 1)$ & $1.28$ & $(-1, \boldsymbol{0}, 1, 1)$ & $2.05$ \\
      & $14$--$15$ & $(-1, 1, 1, 1)$ & $1.28$ & $(-1, 1, 1, 1)$ & $1.28$ \\
      & $16$ & $(-1, \boldsymbol{1}, 1, 1)$ & $1.28$ & $(-1, \boldsymbol{0}, 1, 1)$ & $2.05$ \\
      & $17$ to $55$ & $(-1, 0, 1, 1)$ & $2.05$ & $(-1, 0, 1, 1)$ & $2.05$ \\
\bottomrule
\end{tabular}
\caption{Double pendulum, $q = 0.3$ and $q = 0.5$, $\ell = 0.4$. Same as Table~\ref{tab:linnl}, with the components
that differ in bold. The last row of each $q$ holds for every resolution from that $M$ up to $55$.}
\label{tab:linnl_q}
\end{table}

The gain $\hat K_{\mathrm{obs}}$ depends on $q$ but not on the box (Table~\ref{tab:dpend_q}), as expected, since in
cells $A$, $B$, $\kappa$, and hence $P_\infty$, are the same for both boxes. With the linearized dynamics the whole
problem in cells is the same for both boxes, so the later start with $\ell = 0.8$ comes from the nonlinear terms,
which at equal $M$ are larger on the larger cells. The nonlinear terms do not always delay it. With $q = 0.3$ and
$\ell = 0.4$ the gain of the nonlinear problem is the same from $M = 7$, and that of the linearized problem still
changes at $M = 11$ and $M = 12$.

\begin{table}[H]
\centering
\small
\renewcommand{\arraystretch}{0.9}
\begin{tabular}{cccccc}
\toprule
 & \multicolumn{3}{c}{same gain from} & & \\
\cmidrule(lr){2-4}
$q$ & nonlinear, $\ell = 0.4$ & linearized, $\ell = 0.4$ & nonlinear, $\ell = 0.8$ & $\hat K_{\mathrm{obs}}/\kappa$ & $\rho$ \\
\midrule
$0.2$ & $M = 15$ & $M = 15$ & $M = 19$ & $(-3, -1, 3, 1)$ & $1.28$ \\
$0.3$ & $M = 7$  & $M = 13$ & $M = 10$ & $(-2, 1, 2, 1)$  & $1.32$ \\
$0.5$ & $M = 17$ & $M = 16$ & $M = 27$ & $(-1, 0, 1, 1)$  & $2.05$ \\
\bottomrule
\end{tabular}
\caption{Double pendulum. Resolution from which the axis gain is the same at every computed $M$ up to $55$, and
that gain in multiples of $\kappa$, with $\rho(A + B\hat K_{\mathrm{obs}})$. With $\ell = 0.4$ every $M$ from $5$ to
$55$ was computed. With $\ell = 0.8$ the computed resolutions are $M = 5, \dots, 20$ and $M = 25, 30, \dots, 55$, and
also $M = 21, \dots, 29$ for $q = 0.5$.}
\label{tab:dpend_q}
\end{table}

In all three cases $\rho(A + B\hat K_{\mathrm{obs}}) > 1$, so the origin is unstable
(Theorem~\ref{thm:localcrit}). Each closed loop was simulated with its own dynamics from the same $512$ initial
states, in cells, and no trajectory converges with either dynamics. With $q = 0.2$, from $M = 17$ the median
amplitude is between $2.50$ and $2.54$ cells with the linearized dynamics and between $2.53$ and $2.59$ cells with
the nonlinear one.

% English version of sec6_es/02_descomposicion.tex, translated on 2026-12-02. The Spanish file is the reference text
% and carries the notes on where each number comes from.
% Experiment 2 of Juan's plan (experimentos.tex, Section 2): LQR, discrete actions with the exact value, discrete
% actions with the interpolated value, and grid-based dynamic programming.
\subsubsection{Quantization and Interpolation}\label{sec:abcd}

With $q = 0.2$, the LQR gain rounded to the grid of actions stabilizes the origin, with $\rho = 0.98$, and the gain
of dynamic programming does not, with $\rho = 1.28$ (Table~\ref{tab:abcd}, columns B and D). The instability cannot
then be attributed to the actions being discrete. To see where it comes from, we separate the three ways in which
grid-based dynamic programming differs from the discounted LQR of the linearization:
\begin{enumerate}[label=(\roman*), itemsep=1pt, topsep=4pt]
  \item the actions are multiples of $\Delta u$;
  \item the value at the successor state is interpolated between grid points;
  \item the values that are interpolated are not those of the LQR, but those that result from solving the
        discretized problem.
\end{enumerate}
Let $V^*(x) = x^\top P^* x$ be the optimal cost of the discounted LQR of the linearization and $u = K^* x$ its
policy, where $P^*$ is positive definite and
\[
P^* = Q + K^{*\top} R K^* + \gamma\,(A + BK^*)^\top P^* (A + BK^*),
\qquad
K^* = -\gamma\,(R + \gamma B^\top P^* B)^{-1} B^\top P^* A.
\]
The first equality says that $V^*(x)$ is the cost of following $u = K^* x$, and the second that $K^* x$ minimizes
$x^\top Q x + u^\top R u + \gamma\,V^*(Ax + Bu)$.

At the grid points $\xi = \pm\delta e_i$ we compare four actions:
\begin{enumerate}[itemsep=2pt]
  \item[(A)] \emph{LQR:} $u_A(\xi) = K^*\xi$.
  \item[(B)] \emph{Discrete actions, exact value:} $u_B(\xi)$ minimizes
        $\xi^\top Q\xi + u^\top R u + \gamma\,V^*(A\xi + Bu)$ over $u \in \U^\delta$. With a single actuator this
        expression is quadratic in $u$, with its minimum at $K^*\xi$, so $u_B(\xi)$ is the LQR action, $K^*\xi$,
        rounded to the nearest action of the grid.
  \item[(C)] \emph{Discrete actions, interpolated value:} $u_C(\xi)$ minimizes the same expression with $V^*$
        replaced by $\tilde V^*$, its interpolation from the grid points (Definition~\ref{def:lambda}).
  \item[(D)] \emph{Grid-based dynamic programming:} $u_D(\xi) = \pi^\delta(\xi)$. The values interpolated are not those of
        $V^*$ but those that result from solving the discretized problem.
\end{enumerate}
Cases B and C use the linearized dynamics and have no box, and ties are broken as in
Definition~\ref{def:tiebreak}. In each case the axis gain is read as in Definition~\ref{def:gain},
$\hat K e_i = u(\delta e_i)/\delta$. Table~\ref{tab:abcd} gives it in multiples of $\kappa$, with $\rho(A + B\hat K)$.

\begin{table}[H]
\centering
\scriptsize
\setlength{\tabcolsep}{4pt}
\renewcommand{\arraystretch}{0.85}
\begin{tabular}{ccccccccc}
\toprule
 & \multicolumn{2}{c}{A: LQR} & \multicolumn{2}{c}{B: exact value} & \multicolumn{2}{c}{C: interpolated value}
 & \multicolumn{2}{c}{D: dynamic programming} \\
\cmidrule(lr){2-3}\cmidrule(lr){4-5}\cmidrule(lr){6-7}\cmidrule(lr){8-9}
$q$ & $K^*/\kappa$ & $\rho$ & $\hat K_B/\kappa$ & $\rho$ & $\hat K_C/\kappa$ & $\rho$ & $\hat K_D/\kappa$ & $\rho$ \\
\midrule
$0.1$ & $(0.24, 2.18, 3.67, 3.90)$ & $0.94$ & $(0, 2, 4, 4)$ & $0.98$ & $(0, 0, 5, 3)$ & $1.002$ & $(-8, -1, 8, 1)$ & $1.06$ \\
$0.2$ & $(0.12, 1.09, 1.84, 1.95)$ & $0.94$ & $(0, 1, 2, 2)$ & $0.98$ & $(0, 0, 1, 0)$ & $1.045$ & $(-3, -1, 3, 1)$ & $1.28$ \\
$0.3$ & $(0.08, 0.73, 1.22, 1.30)$ & $0.94$ & $(0, 1, 1, 1)$ & $1.12$ & $(0, 0, 1, 1)$ & $1.005$ & $(-2, 1, 2, 1)$  & $1.32$ \\
$0.5$ & $(0.05, 0.44, 0.73, 0.78)$ & $0.94$ & $(0, 0, 1, 1)$ & $2.15$ & $(0, 0, 1, 0)$ & $1.130$ & $(-1, 0, 1, 1)$  & $2.05$ \\
\bottomrule
\end{tabular}
\caption{Double pendulum. Axis gain, in multiples of $\kappa$, and spectral radius of the closed loop for the four
constructions. B and C do not depend on $M$. D is the gain $\hat K_{\mathrm{obs}}$ of Table~\ref{tab:dpend_q}, and
for $q = 0.1$ the gain found with the nonlinear dynamics at every computed resolution, $M = 10, 15, \dots, 55$, with
$\ell = 0.4$.}
\label{tab:abcd}
\end{table}

In B and C the minimizer is unique at the eight points. In B it coincides, for the four values of $q$, with
$K^*\delta e_i$ rounded component by component. In B, C and D the actions at $\delta e_i$ and $-\delta e_i$ are
opposite. Measured in cells, B and C are the same for every $\delta$, because $V^*$ and its interpolation scale as
$\delta^2$.

With $q = 0.1$ and $q = 0.2$ the three steps are separate. From A to B only the set of actions changes~(i), and the
closed loop stays stable, with $\rho$ going from $0.94$ to $0.98$ in both cases. With $q = 0.2$ the $512$
trajectories simulated with the rounded LQR converge. From B to C only the interpolation of one step changes~(ii),
and that is enough to lose stability, narrowly with $q = 0.1$ ($\rho = 1.002$ and $\rho = 1.045$). From C to D the
values that are interpolated change~(iii), and the gain ends up farther still from the LQR, with $\rho = 1.06$ and
$\rho = 1.28$. The component along $\theta_1$, which is zero in B and C and positive in the LQR, is negative.

The difference between C and D is not due to the interpolation of one step. In C the value is $V^*$, interpolated
once. In D it is the value of the discretized problem, in which every later step also has discrete actions and an
interpolated value. Nor is it due to the nonlinear terms, since for $q = 0.2$, $0.3$ and $0.5$ dynamic programming
on the linearized dynamics gives the same gain D (Section~\ref{sec:linnl}).

In C the chosen action is no longer the one closest to $K^*\xi$, because the interpolation of $V^*$ is greater than
or equal to $V^*$. If $y$ falls in a cell of sides $\delta_i$, and $t_i \in [0, 1]$ is its position within the cell
in coordinate $i$, then
\[
\tilde V^*(y) = V^*(y) + \sum_i P^*_{ii}\,\delta_i^2\, t_i (1 - t_i).
\]
The excess is zero at the grid points and largest at the center of the cell. In C one minimizes the expression of B
plus $\gamma$ times that excess, evaluated at the successor $A\xi + Bu$, which favors the actions whose successor
falls near a grid point.

With $q = 0.3$ and $q = 0.5$ the split is different. Rounding alone already makes the loop unstable, with
$\rho = 1.12$ and $\rho = 2.15$. With large action steps, discretizing the actions is enough. In those two cases the
interpolation of one step lowers the spectral radius, to $1.005$ and $1.130$, without bringing it below $1$. In the
four cases the gain changes from B to C and again from C to D, the component along $\theta_1$ is zero in B and C and
negative in D, and the spectral radius of D is larger than that of C.

In summary, with small action steps discretizing the actions does not destabilize the origin, and interpolating the
value does, already in a single step. Solving the full discretized problem moves the gain farther still from the LQR.
With large action steps, discretizing the actions is enough by itself. These four values of $q$ say nothing about
the limit $\kappa \to 0$, which is not the refinement of Theorem~\ref{thm:refine}, where $\kappa$ is fixed.

% English version of sec6_es/03_precision.tex, translated on 2026-12-02. The Spanish file is the reference text
% and carries the notes on where each number comes from.
% Experiment 3 of Juan's plan (experimentos.tex, Section 3): Bellman residual and certified actions.
\subsubsection{Numerical Accuracy of the Policies}\label{sec:accuracy}

Theorem~\ref{thm:refine} and Corollary~\ref{cor:gain} are about the optimal actions of the finite problem. The
corollary says that the axis gain $\hat K^\delta$, which is read from the optimal actions at the points
$\delta e_i$, equals $\hat K_\infty$ at fine resolutions. In the experiments those actions come from an iterative
algorithm that stops at a given tolerance. We check that the actions at the points $\pm\delta e_i$, which in cells are
$\pm e_i$, do not depend on that tolerance, and we give a condition which ensures that they are those of the finite
problem, that is, that the computed gain is $\hat K^\delta$. All the gains and spectral radii of this section depend
on those actions.

We work on the problem in cells $P_M$ (Definition~\ref{def:PM}). For a function $W$ on the states of $P_M$, let
$H_M[W](k, v)$ be the expression of $H_M(k, v)$ in Definition~\ref{def:costs} with $W$ in place of $U_M$, and let
\[
\F_M[W](k) = \min_v H_M[W](k, v)
\]
be the dynamic programming operator of $P_M$, in cost form. With this notation $H_M(k, v) = H_M[U_M](k, v)$ and,
by Lemma~\ref{lem:costs}, $U_M = \F_M[U_M]$. Let $\tilde U_M$ be the cost that the algorithm returns when it stops,
and $\tilde H_M(k, v) = H_M[\tilde U_M](k, v)$. With $\|W\|_\infty = \max_k |W(k)|$, the Bellman residual is
\[
r_M = \bigl\|\F_M[\tilde U_M] - \tilde U_M\bigr\|_\infty.
\]
The interpolation weights are nonnegative and sum to one, so that, for two functions $W$ and $W'$ and every $k$ and
$v$,
\begin{equation}\label{eq:Hlip}
\bigl|H_M[W](k, v) - H_M[W'](k, v)\bigr| \le \gamma\,\|W - W'\|_\infty.
\end{equation}
The minima over $v$ of two functions differ by at most the maximum of their difference, so $\F_M$ is a contraction
of modulus $\gamma$:
\[
\bigl\|\F_M[W] - \F_M[W']\bigr\|_\infty \le \gamma\,\|W - W'\|_\infty.
\]
Then, since $U_M = \F_M[U_M]$, by the triangle inequality and the contraction,
\[
\bigl\|\tilde U_M - U_M\bigr\|_\infty
\le \bigl\|\tilde U_M - \F_M[\tilde U_M]\bigr\|_\infty + \bigl\|\F_M[\tilde U_M] - \F_M[U_M]\bigr\|_\infty
\le r_M + \gamma\,\bigl\|\tilde U_M - U_M\bigr\|_\infty,
\]
and therefore the residual bounds the error of the computed cost:
\[
\bigl\|\tilde U_M - U_M\bigr\|_\infty \le \frac{r_M}{1 - \gamma}.
\]
It remains to see whether the action that the algorithm chooses at a point $k$ is the optimal one of $P_M$. The
algorithm compares the actions by their computed cost $\tilde H_M(k, v)$ and chooses the one of least cost,
$\tilde v(k)$. The optimal action is the one of least exact cost $H_M(k, v)$ (Lemma~\ref{lem:costs}). They may not
coincide, because each computed cost has an error. That error is bounded with \eqref{eq:Hlip}, taking
$W = \tilde U_M$ and $W' = U_M$, and with the bound on the error of the cost:
\[
\bigl|\tilde H_M(k, v) - H_M(k, v)\bigr|
\;\le\; \gamma\,\bigl\|\tilde U_M - U_M\bigr\|_\infty
\;\le\; \frac{\gamma\, r_M}{1 - \gamma}.
\]
Let $\tilde\Delta_M(k)$ be the difference between the computed cost of the second-best action and that of
$\tilde v(k)$,
\[
\tilde\Delta_M(k) = \min_{v \ne \tilde v(k)} \bigl[\tilde H_M(k, v) - \tilde H_M(k, \tilde v(k))\bigr].
\]
The error bound says that, for every action $w$,
\[
\tilde H_M(k, w) - \frac{\gamma\, r_M}{1 - \gamma}
\;\le\; H_M(k, w) \;\le\;
\tilde H_M(k, w) + \frac{\gamma\, r_M}{1 - \gamma}.
\]
We take the left inequality with $w = v$, an action other than $\tilde v(k)$, and the right one with
$w = \tilde v(k)$:
\[
H_M(k, v) \ge \tilde H_M(k, v) - \frac{\gamma\, r_M}{1 - \gamma},
\qquad
H_M(k, \tilde v(k)) \le \tilde H_M(k, \tilde v(k)) + \frac{\gamma\, r_M}{1 - \gamma}.
\]
Subtracting the second from the first, and using the definition of $\tilde\Delta_M(k)$,
\[
H_M(k, v) - H_M(k, \tilde v(k))
\;\ge\; \tilde H_M(k, v) - \tilde H_M(k, \tilde v(k)) - \frac{2\gamma\, r_M}{1 - \gamma}
\;\ge\; \tilde\Delta_M(k) - \frac{2\gamma\, r_M}{1 - \gamma}.
\]
Therefore, if
\begin{equation}\label{eq:cert}
\tilde\Delta_M(k) > \frac{2\gamma\, r_M}{1 - \gamma},
\end{equation}
the exact cost of $\tilde v(k)$ is less than that of any other action, so $\tilde v(k)$ is the only optimal action
of $P_M$ at $k$, that is, $J_M(k) = \{\tilde v(k)\}$. We then say that the action is certified. With
$\gamma = 0.99$,
\[
\frac{2\gamma}{1 - \gamma} = \frac{2 \times 0.99}{1 - 0.99} = \frac{1.98}{0.01} = 198,
\]
which means that the condition requires $\tilde\Delta_M(k)$ to exceed $198$ times the residual. The condition uses
nothing specific to the points $\pm e_i$. It holds at any point $k$ of the grid, and applied to a finite set $S$ it
certifies the actions that Theorem~\ref{thm:refine} is about. Here we apply it to the $\pm e_i$ because the axis gain
comes from them.
We solved $M = 10$, $15$ and $30$, with $q = 0.2$ and $\ell = 0.4$, for the nonlinear dynamics and for the
linearized one. The computation was done in double precision, directly on $P_M$, so the costs are in cells. Policy
evaluation stops when two successive iterates of $\tilde U_M$ differ by less than $\tau$ at every point, with
$\tau = 1$, $10^{-2}$, $10^{-4}$, $10^{-6}$ and $10^{-8}$. Each tolerance was solved from scratch, from the same
initial policy. The residual was evaluated on the whole grid, and $\tilde\Delta_M$ at the eight points $\pm e_i$,
one in each direction of each of the four coordinates (Table~\ref{tab:cert}). In the thirty cases the residual was
smaller than the tolerance, $r_M < \tau$.

\begin{table}[H]
\centering
\small
\renewcommand{\arraystretch}{0.9}
\begin{tabular}{cccccccc}
\toprule
 & & & \multicolumn{5}{c}{tolerance $\tau$} \\
\cmidrule(lr){4-8}
$M$ & dynamics & $\min\tilde\Delta_M$ & $1$ & $10^{-2}$ & $10^{-4}$ & $10^{-6}$ & $10^{-8}$ \\
\midrule
\multicolumn{8}{l}{(a)} \\[2pt]
$10$ & linearized & $8.16$ & $0.056$ & $4.8$ & $6.4\times10^{2}$ & $4.7\times10^{4}$ & $4.4\times10^{6}$ \\
$10$ & nonlinear & $0.32$ & $0.0038$ & $0.27$ & $26$ & $3.1\times10^{3}$ & $1.8\times10^{5}$ \\
$15$ & linearized & $5.30$ & $0.043$ & $3.1$ & $3.0\times10^{2}$ & $3.7\times10^{4}$ & $3.9\times10^{6}$ \\
$15$ & nonlinear & $5.25$ & $0.053$ & $3.4$ & $2.9\times10^{2}$ & $2.7\times10^{4}$ & $2.7\times10^{6}$ \\
$30$ & linearized & $27.35$ & $1.6$ & $20$ & $1.3\times10^{4}$ & $1.0\times10^{6}$ & $3.0\times10^{7}$ \\
$30$ & nonlinear & $27.21$ & $1.2$ & $70$ & $4.1\times10^{3}$ & $4.6\times10^{5}$ & $2.5\times10^{7}$ \\
\midrule
\multicolumn{8}{l}{(b)} \\[2pt]
$10$ & linearized & $8.16$ & $4$ & $8$ & $8$ & $8$ & $8$ \\
$10$ & nonlinear & $0.32$ & $4$ & $6$ & $8$ & $8$ & $8$ \\
$15$ & linearized & $5.30$ & $0$ & $8$ & $8$ & $8$ & $8$ \\
$15$ & nonlinear & $5.25$ & $2$ & $8$ & $8$ & $8$ & $8$ \\
$30$ & linearized & $27.35$ & $8$ & $8$ & $8$ & $8$ & $8$ \\
$30$ & nonlinear & $27.21$ & $8$ & $8$ & $8$ & $8$ & $8$ \\
\bottomrule
\end{tabular}
\caption{Double pendulum, $q = 0.2$, $\ell = 0.4$, double precision. Here
$\min\tilde\Delta_M = \min\{\tilde\Delta_M(k) : k = \pm e_1, \dots, \pm e_4\}$ is the smallest, over the eight points
$\pm e_i$, of the differences $\tilde\Delta_M(k)$ between the computed cost of the second-best action and that of the
chosen one. (a)~For each tolerance $\tau$, ratio between $\min\tilde\Delta_M$ and the right-hand side of
\eqref{eq:cert}, $2\gamma\, r_M/(1 - \gamma) = 198\, r_M$, both computed with that tolerance. The eight actions are
certified if it is greater than $1$. (b)~Number of certified actions, out of the eight. The third column gives
$\min\tilde\Delta_M$ computed with $\tau = 10^{-8}$.}
\label{tab:cert}
\end{table}

In the six cases the axis gain is the same with the five tolerances, and it is that of Table~\ref{tab:linnl}. The
actions at $e_i$ and $-e_i$ are opposite in every case, and with $\tau \le 10^{-4}$ the policy coincides with that
of $\tau = 10^{-8}$ on the whole grid.

That the gain does not change is not enough to certify it. With $\tau = 1$ the gain is already the final one, and
yet at $M = 10$ and $M = 15$ condition \eqref{eq:cert} fails at four or more of the eight points
(Table~\ref{tab:cert}). At $M = 30$ it holds at all eight, with ratios $1.6$ and $1.2$.

For the other tolerances the table can be read with a single number. Since $r_M < \tau$, condition \eqref{eq:cert}
holds at the eight points whenever $\min\tilde\Delta_M > 198\,\tau$. With $\tau = 10^{-2}$ that threshold is $1.98$,
and every row exceeds it except that of $M = 10$ with the nonlinear dynamics, where $\min\tilde\Delta_M = 0.32$.
There the two actions at $\pm e_2$ are left uncertified. With $\tau = 10^{-4}$ the threshold is $0.02$, and all
eight are certified in the six cases. With $\tau = 10^{-8}$ the ratio is greater than $10^5$ in the six cases, far
above the rounding error of double precision.

The grids of Sections~\ref{sec:linnl} and~\ref{sec:abcd} were solved in single precision, which rounds more than
double precision. To see whether that alters the gains, we repeated in double precision, with $\tau = 10^{-8}$ and
$\ell = 0.4$, both dynamics at every $M$ from $5$ to $20$ for $q = 0.2$, $0.3$ and $0.5$, and at $M = 30$ for
$q = 0.2$. In all $98$ cases the eight actions are certified. The axis gain agrees with that of single precision in
$96$. There are two exceptions. The first is $q = 0.2$, $M = 10$, with the nonlinear dynamics, where single
precision gives another action at $\pm e_2$, which is the point with the smallest difference in
Table~\ref{tab:cert}. The second is $q = 0.3$, $M = 11$, with the linearized dynamics, where it also gives another
action at $\pm e_2$. Tables~\ref{tab:linnl} and~\ref{tab:linnl_q} carry the certified values.

The gains with $M$ greater than $20$ come only from the single-precision computation and are not certified, except
that of $q = 0.2$ with $M = 30$.

% English version of sec6_es/04_celdas.tex, translated on 2026-12-02. The Spanish file is the reference text
% and carries the notes on where each number comes from.
% Experiment 4 of Juan's plan (experimentos.tex, Section 4): trajectories in cell coordinates.
% Figures: sec6_en/fig_amplitude.tex and sec6_en/fig_trajectories.tex (copies of the Spanish ones, labels translated).
\subsubsection{Trajectories in Cell Coordinates}\label{sec:cells}

In the three cases of Table~\ref{tab:dpend_q} the origin is unstable and no trajectory converges. We look at where
the state goes, with $q = 0.2$ and $\ell = 0.4$, in cell coordinates. Let
\[
z_t = \frac{x_t}{\delta}, \qquad \Pi_M(z) = \frac{\pi^\delta(\delta z)}{\delta}
\]
be the state and the interpolated policy measured in cells. The closed loop then reads
\[
z_{t+1} = G_M(z_t), \qquad G_M(z) = \frac{1}{\delta}\, f\bigl(\delta z,\, \delta\,\Pi_M(z)\bigr).
\]
By Corollary~\ref{cor:map}, on a bounded region in which the optimal actions of the limit problem are unique, $G_M$
converges uniformly to $G_\infty(z) = Az + B\,\Pi_\infty(z)$, which does not depend on $M$.
Corollary~\ref{cor:confine} adds that, if $G_\infty$ sends a region $K$ into its interior, at distance at least
$\eta > 0$ from the boundary, then on every fine grid the state that starts in $\delta K$ stays in $\delta K$. This
experiment looks at the two things that the corollary brings into play: its conclusion, that the state stays in a
region which is the same in cells for all fine grids, and its hypothesis. In the double pendulum the angle cells and
the velocity cells have different sides, and $z_t$ is obtained by dividing each coordinate of $x_t$ by the side of
its cell. We call the amplitude of a trajectory over a time window the largest value of $\max_i |z_{t,i}|$ in that
window.

\paragraph{The conclusion of the corollary.}
We simulate the closed loop for $4000$ steps from $512$ states less than $3$ cells from the origin, the same in
cells for every $M$. Figure~\ref{fig:dpend_amp} gives the median amplitude over the last quarter of the simulation,
for every $M$ from $5$ to $55$ and for both dynamics. Below $M = 15$, where the axis gain still changes
(Table~\ref{tab:linnl}), the median ranges from $2.3$ to $4.8$ cells. From $M = 17$ it stays between $2.50$ and $2.59$
cells with both dynamics, and in physical units it shrinks as $\delta$. Up to $M = 16$ some of the trajectories
leave the box, and the median is taken over those that do not. From $M = 17$ none leaves.

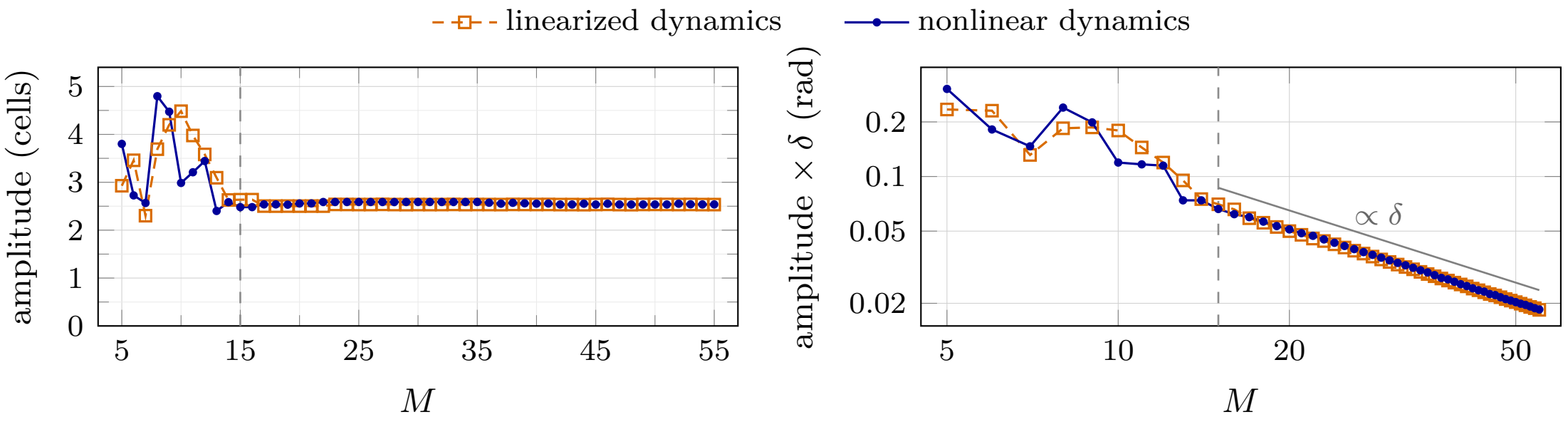
\begin{figure}[H]
\centering
% English copy of sec6_es/fig_amplitud.tex (2026-12-02): same data, only the labels are translated. If the figure is
% regenerated or edited, change both files.
% Generado el 2026-11-29. Mediana de la amplitud (ultimo cuarto de 4000 pasos, 512 estados iniciales) para todos los
% M de 5 a 55, q = 0.2, caja 0.4. No lineal: nonlin.jsonl y sweep_nl_fill.log; linealizada: sweep_lin.log (udesa).
\begin{tikzpicture}
\begin{groupplot}[
  group style={group size=2 by 1, horizontal sep=1.7cm},
  scale only axis, width=0.36\linewidth, height=2.4cm,
  xmin=3, xmax=57, xtick={5,15,25,35,45,55}, xlabel={$M$},
  tick label style={font=\scriptsize}, label style={font=\footnotesize},
  minor x tick num=1, minor y tick num=1, grid=both,
  major grid style={line width=0.2pt, draw=black!18}, minor grid style={line width=0.2pt, draw=black!8},
  nl/.style={blue!60!black, line width=0.6pt, mark=*, mark size=0.8pt},
  lin/.style={orange!85!black, line width=0.6pt, densely dashed, mark=square, mark size=1.5pt, mark options={solid}},
]
\nextgroupplot[ylabel={amplitude (cells)}, ymin=0, ymax=5.4, ytick={0,1,2,3,4,5},
  legend style={at={(1.12,1.06)}, anchor=south, legend columns=2, font=\scriptsize, draw=none,
                /tikz/every even column/.append style={column sep=0.5cm}}]
  \draw[black!45, dashed, line width=0.5pt] (axis cs:15,0) -- (axis cs:15,5.4);
  \addplot[lin] coordinates {
    (5,2.9270) (6,3.4590) (7,2.3020) (8,3.6910) (9,4.1990) (10,4.4840) (11,3.9770) (12,3.5810) (13,3.0940) (14,2.6300)
    (15,2.6360) (16,2.6370) (17,2.5030) (18,2.5020) (19,2.5030) (20,2.5020) (21,2.5030) (22,2.5020) (23,2.5380) (24,2.5370)
    (25,2.5350) (26,2.5350) (27,2.5390) (28,2.5350) (29,2.5330) (30,2.5350) (31,2.5340) (32,2.5350) (33,2.5380) (34,2.5340)
    (35,2.5360) (36,2.5350) (37,2.5340) (38,2.5380) (39,2.5370) (40,2.5360) (41,2.5370) (42,2.5340) (43,2.5340) (44,2.5320)
    (45,2.5360) (46,2.5390) (47,2.5340) (48,2.5320) (49,2.5370) (50,2.5380) (51,2.5370) (52,2.5350) (53,2.5370) (54,2.5340)
    (55,2.5340)};
  \addplot[nl] coordinates {
    (5,3.8010) (6,2.7260) (7,2.5670) (8,4.7970) (9,4.4730) (10,2.9860) (11,3.2090) (12,3.4430) (13,2.4010) (14,2.5850)
    (15,2.4810) (16,2.4810) (17,2.5380) (18,2.5380) (19,2.5320) (20,2.5570) (21,2.5580) (22,2.5880) (23,2.5880) (24,2.5880)
    (25,2.5880) (26,2.5880) (27,2.5880) (28,2.5870) (29,2.5880) (30,2.5880) (31,2.5880) (32,2.5880) (33,2.5880) (34,2.5880)
    (35,2.5880) (36,2.5730) (37,2.5530) (38,2.5710) (39,2.5600) (40,2.5530) (41,2.5570) (42,2.5360) (43,2.5360) (44,2.5520)
    (45,2.5350) (46,2.5520) (47,2.5360) (48,2.5350) (49,2.5360) (50,2.5360) (51,2.5360) (52,2.5520) (53,2.5400) (54,2.5370)
    (55,2.5380)};
  \legend{linearized dynamics, nonlinear dynamics}
\nextgroupplot[ylabel={amplitude $\times\,\delta$ (rad)}, xmode=log, ymode=log, xmin=4.5, xmax=60,
  xtick={5,10,20,50}, xticklabels={5,10,20,50}, ymin=0.015, ymax=0.4, ytick={0.02,0.05,0.1,0.2},
  yticklabels={0.02,0.05,0.1,0.2}, minor x tick num=0, minor y tick num=0]
  \draw[black!45, dashed, line width=0.5pt] (axis cs:15,0.015) -- (axis cs:15,0.4);
  \addplot[black!50, line width=0.5pt, domain=15:55, samples=2] {1.3/x} node[pos=0.5, above, font=\scriptsize, black!60] {$\propto \delta$};
  \addplot[lin] coordinates {
    (5,0.2342) (6,0.2306) (7,0.1315) (8,0.1845) (9,0.1866) (10,0.1794) (11,0.1446) (12,0.1194) (13,0.0952) (14,0.0751)
    (15,0.0703) (16,0.0659) (17,0.0589) (18,0.0556) (19,0.0527) (20,0.0500) (21,0.0477) (22,0.0455) (23,0.0441) (24,0.0423)
    (25,0.0406) (26,0.0390) (27,0.0376) (28,0.0362) (29,0.0349) (30,0.0338) (31,0.0327) (32,0.0317) (33,0.0308) (34,0.0298)
    (35,0.0290) (36,0.0282) (37,0.0274) (38,0.0267) (39,0.0260) (40,0.0254) (41,0.0248) (42,0.0241) (43,0.0236) (44,0.0230)
    (45,0.0225) (46,0.0221) (47,0.0216) (48,0.0211) (49,0.0207) (50,0.0203) (51,0.0199) (52,0.0195) (53,0.0191) (54,0.0188)
    (55,0.0184)};
  \addplot[nl] coordinates {
    (5,0.3041) (6,0.1817) (7,0.1467) (8,0.2399) (9,0.1988) (10,0.1194) (11,0.1167) (12,0.1148) (13,0.0739) (14,0.0739)
    (15,0.0662) (16,0.0620) (17,0.0597) (18,0.0564) (19,0.0533) (20,0.0511) (21,0.0487) (22,0.0471) (23,0.0450) (24,0.0431)
    (25,0.0414) (26,0.0398) (27,0.0383) (28,0.0370) (29,0.0357) (30,0.0345) (31,0.0334) (32,0.0324) (33,0.0314) (34,0.0304)
    (35,0.0296) (36,0.0286) (37,0.0276) (38,0.0271) (39,0.0263) (40,0.0255) (41,0.0249) (42,0.0242) (43,0.0236) (44,0.0232)
    (45,0.0225) (46,0.0222) (47,0.0216) (48,0.0211) (49,0.0207) (50,0.0203) (51,0.0199) (52,0.0196) (53,0.0192) (54,0.0188)
    (55,0.0185)};
\end{groupplot}
\end{tikzpicture}
\caption{Double pendulum, $q = 0.2$, $\ell = 0.4$. Median, over $512$ initial states, of the amplitude over the last
quarter of a simulation of $4000$ steps, in cells (left) and multiplied by $\delta$ (right, log--log).
The dashed line marks $M = 15$, from which the axis gain is the same at every computed resolution
(Table~\ref{tab:linnl}).}
\label{fig:dpend_amp}
\end{figure}

To compare the grids with one another we simulate $M = 15$, $25$, $35$, $45$ and $55$ from the same initial state in
cells, so the physical initial state $x_0 = \delta z_0$ changes with $M$. We did it with both dynamics: the
nonlinear loop uses $f$ and the policy computed with $f$, and the linearized one uses $Ax + Bu$ and the policy
computed with $Ax + Bu$. Figure~\ref{fig:tray} shows the first coordinate from $z_0 = (1, 0, 0, 0)$. In cells all the
trajectories do the same. After a transient, the first coordinate stays between $1.7$ and $2.6$ cells, without
returning to zero. In radians that offset shrinks with $\delta$.

\begin{figure}[H]
\centering
\input{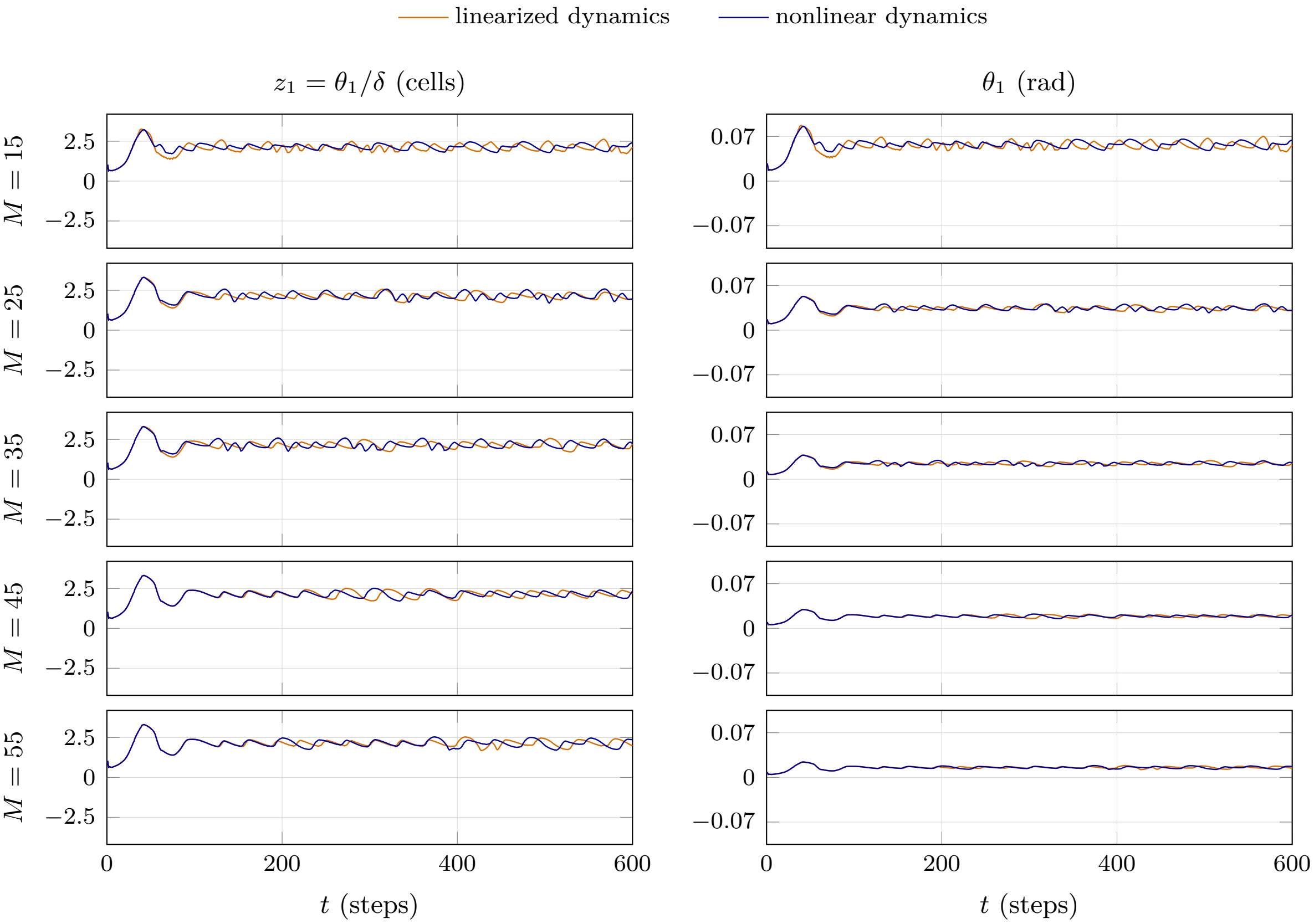}
\caption{Double pendulum, $q = 0.2$, $\ell = 0.4$. First coordinate of the state over the first $600$ steps,
from $z_0 = (1, 0, 0, 0)$, for five resolutions and both dynamics. Left: in cells, with the same scale in the five
rows. Right: in radians, also with the same scale.}
\label{fig:tray}
\end{figure}

The trajectories do not coincide step by step. They separate after a few tens of steps, both between grids and
between the two dynamics. What repeats from one trajectory to another is not the path, but the region in which they
stay.

To see whether the amplitude depends on when it is measured, we repeated the simulation from the $512$ states with
$8000$ steps and measured the amplitude over windows of $1000$ steps (Table~\ref{tab:ventanas}). The first window
contains the transient, in which the state moves more than $6$ cells away. From the second window on, the median no
longer changes up to step $8000$. In the last window the $512$ amplitudes are between $2.38$ and $2.62$ cells with
the nonlinear dynamics and between $2.47$ and $2.68$ with the linearized one.

\begin{table}[H]
\centering
\small
\renewcommand{\arraystretch}{0.9}
\begin{tabular}{cccccccc}
\toprule
 & & \multicolumn{4}{c}{median amplitude in the window (steps)} & \multicolumn{2}{c}{last window} \\
\cmidrule(lr){3-6}\cmidrule(lr){7-8}
dynamics & $M$ & $0$--$1000$ & $1000$--$2000$ & $3000$--$4000$ & $7000$--$8000$ & minimum & maximum \\
\midrule
nonlinear   & $15$ & $7.86$ & $2.48$ & $2.48$ & $2.48$ & $2.38$ & $2.52$ \\
            & $25$ & $6.48$ & $2.59$ & $2.59$ & $2.59$ & $2.55$ & $2.62$ \\
            & $35$ & $6.50$ & $2.59$ & $2.59$ & $2.59$ & $2.53$ & $2.62$ \\
            & $45$ & $6.55$ & $2.54$ & $2.54$ & $2.54$ & $2.47$ & $2.59$ \\
            & $55$ & $6.50$ & $2.54$ & $2.54$ & $2.53$ & $2.46$ & $2.59$ \\
\midrule
linearized  & $15$ & $8.01$ & $2.63$ & $2.64$ & $2.64$ & $2.53$ & $2.68$ \\
            & $25$ & $6.50$ & $2.54$ & $2.54$ & $2.54$ & $2.49$ & $2.59$ \\
            & $35$ & $6.51$ & $2.54$ & $2.54$ & $2.54$ & $2.48$ & $2.59$ \\
            & $45$ & $6.54$ & $2.54$ & $2.53$ & $2.54$ & $2.48$ & $2.58$ \\
            & $55$ & $6.51$ & $2.54$ & $2.54$ & $2.53$ & $2.47$ & $2.59$ \\
\bottomrule
\end{tabular}
\caption{Double pendulum, $q = 0.2$, $\ell = 0.4$. Amplitude in cells, over windows of $1000$ steps of a simulation
of $8000$ steps from $512$ initial states: median in four windows, and minimum and maximum in the last one.}
\label{tab:ventanas}
\end{table}

The state does not oscillate around the origin. Table~\ref{tab:lados} summarizes the same simulations between steps
$1000$ and $8000$, with the nonlinear dynamics. In the $512$ trajectories and at the five resolutions the first
coordinate does not change sign. It stays between $1.65$ and $2.63$ cells on one side or the other, with time
average between $2.13$ and $2.16$, while the other three coordinates oscillate with zero mean. Half of the initial
states end up on each side, as expected from the symmetry of the problem. The amplitude of
Figure~\ref{fig:dpend_amp} is then the distance at which the first coordinate stays, and not the size of an
oscillation around the origin.

\begin{table}[H]
\centering
\small
\renewcommand{\arraystretch}{0.9}
\begin{tabular}{cccccccccc}
\toprule
 & \multicolumn{2}{c}{trajectories} & \multicolumn{3}{c}{$|z_1|$} & \multicolumn{3}{c}{largest value of} & \\
\cmidrule(lr){2-3}\cmidrule(lr){4-6}\cmidrule(lr){7-9}
$M$ & $z_1 > 0$ & $z_1 < 0$ & mean & minimum & maximum & $|z_2|$ & $|z_3|$ & $|z_4|$ & $|\bar u|/\Delta u$ \\
\midrule
$15$ & $253$ & $259$ & $2.15$ & $1.74$ & $2.52$ & $1.51$ & $0.27$ & $1.39$ & $0.27$ \\
$25$ & $251$ & $261$ & $2.16$ & $1.68$ & $2.62$ & $1.77$ & $0.42$ & $1.74$ & $0.27$ \\
$35$ & $251$ & $261$ & $2.16$ & $1.66$ & $2.63$ & $2.04$ & $0.41$ & $2.01$ & $0.27$ \\
$45$ & $251$ & $261$ & $2.13$ & $1.65$ & $2.61$ & $2.03$ & $0.39$ & $2.01$ & $0.27$ \\
$55$ & $251$ & $261$ & $2.13$ & $1.66$ & $2.59$ & $1.99$ & $0.39$ & $1.96$ & $0.27$ \\
\bottomrule
\end{tabular}
\caption{Double pendulum, $q = 0.2$, $\ell = 0.4$, nonlinear dynamics. The $512$ trajectories between steps $1000$
and $8000$, in cells: how many stay with the first coordinate positive and how many with it negative; time average
of $|z_1|$, and its minimum and maximum values over all the trajectories; largest value of the other three
coordinates, whose time average is zero; and time average of the action, $\bar u$, in action steps.}
\label{tab:lados}
\end{table}

The mean action is $0.27$ action steps. It is the one that keeps the linearized system in equilibrium at that
point. Since $A e_1 = e_1 + 0.98\,B$, the state $a\,e_1$ is an equilibrium with the constant action $-0.98\,a$, and
for $a = 2.14$ cells that action is $0.27\,\Delta u$. That value is not in the grid of actions, which only has
integer multiples of $\Delta u$. With the linearized dynamics the values of Table~\ref{tab:lados} are the same from
$M = 25$.

Corollary~\ref{cor:confine} asks two things of the limit problem. The first is that of Corollary~\ref{cor:map},
namely that in the region the optimal actions are unique, so that for large $M$ the policy in cells no longer
changes. Since we do not know $\Pi_\infty$, we compare the policies of the grids with one another. We take the
region that the state visits, that is, the cells visited, after step $1000$, by the $512$ trajectories of the
linearized closed loop with $M = 55$. They are $48$ cells, contained in $|z_1| \le 3$, $|z_2| \le 2$,
$|z_3| \le 1$, $|z_4| \le 2$, and they have $272$ corners. Table~\ref{tab:esquinas} counts at how many of those
corners the action of each grid differs from that of the linearized grid with $M = 55$.

\begin{table}[H]
\centering
\small
\renewcommand{\arraystretch}{0.9}
\begin{tabular}{ccccc}
\toprule
dynamics & $M = 25$ & $M = 35$ & $M = 45$ & $M = 55$ \\
\midrule
linearized & $1$ & $1$ & $1$ & $0$ \\
nonlinear  & $13$ & $7$ & $4$ & $3$ \\
\bottomrule
\end{tabular}
\caption{Double pendulum, $q = 0.2$, $\ell = 0.4$. Number of corners, among the $272$ of the cells that the state
visits, at which the action of each grid differs from that of the linearized grid with $M = 55$.}
\label{tab:esquinas}
\end{table}

With the linearized dynamics the policy is the same from $M = 25$, except at one corner. With the nonlinear one the
differences go down under refinement, from $13$ to $3$. This is what Corollary~\ref{cor:map} predicts, although it
does not prove it. These policies were computed in single precision and, away from the points $\pm e_i$, they are
not certified (Section~\ref{sec:accuracy}).

The second thing that the corollary asks for is a region $K$ that $G_\infty$ sends into its interior, at distance
at least $\eta$ from the boundary. We did not construct it, and it remains open.
What the simulations do show is the conclusion of the corollary on the trajectories studied. The state stays in a
bounded region, the same in cells for the five resolutions, whose physical size is proportional to $\delta$. This
does not follow from Theorem~\ref{thm:localcrit}, which only gives a local stability criterion, nor from the
convergence of $G_M$ to $G_\infty$ by itself. That the maps are close at each step does not imply that the long-run
behavior is the same.

% English version of sec6_es/05_carro.tex, translated on 2026-12-02. The Spanish file is the reference text
% and carries the notes on where each number comes from.
% Experiment 5 of Juan's plan (experimentos.tex, Section 5): double pendulum on a cart.
% Figures: sec6_en/fig_spectrum.tex and sec6_en/fig_episodes.tex (copies of the Spanish ones, labels translated).
% Four passages of 6.2.1 and 6.2.2 were rewritten on 2026-12-02 in both languages, because the earlier text did not
% say exactly what the data show (udesa ~/grid_check_juan/exp5_check.py, exp5_check.log). The user approved the
% wording the same day, after rereading it in context.
\subsection{Double Pendulum on a Cart}\label{sec:cart}

This experiment lies outside the assumptions of Theorem~\ref{thm:refine}: the reward is not quadratic, the action
step is not chosen proportional to the side of the cell, and since the cells have different sides in each
coordinate there is no single $\kappa$. Also, we use a single resolution, because of its computational cost. With
$25$ points per axis the policy has $2.4 \times 10^8$ states and takes about $9$~GB of memory, although it is
computed on a desktop RTX~3090 GPU. Each additional point per axis multiplies the number of states by
$(26/25)^6 \approx 1.27$. Even so, grid-based dynamic programming solves the swing-up, which is to take the two
pendulums from the bottom to the top with a single force on the cart. It is an underactuated system of six
dimensions, which for a grid is not a low dimension. The free double pendulum is chaotic at large
amplitudes~\citep{shinbrot1992chaos}, and those are the ones the swing-up goes through. The experiment also shows
how Theorem~\ref{thm:localcrit}, read from the table, explains what happens near the equilibrium.

A cart pushed by a force $|u| \le 60$ carries the double pendulum. The state is
$x = (x_c, \dot x_c, \theta_1, \omega_1, \theta_2, \omega_2)$. The policy is computed on the box $|x_c| \le 2.5$,
$|\dot x_c| \le 8$, $|\theta_i| \le \pi$, $|\omega_i| \le 15$, with $25$ points per axis, $41$ actions,
$\gamma = 0.999$, Euler steps of $0.02$, and a reward built from the cosines of the angles, the energy, and a bonus
near the top. The action step is $\Delta u = 3$, and the sides of the cells are $0.21$ in $x_c$, $0.67$ in
$\dot x_c$, $0.26$ in the angles and $1.25$ in the angular velocities.

The grid does not stabilize the equilibrium (Section~\ref{sec:cart_spec}), and for that reason we combine it with an
LQR, which does stabilize it but is only useful near it. The LQR is computed with the linearization, and far from the
equilibrium it would ask for forces larger than the maximum. We use the LQR of the linearization at the upper
equilibrium, with $Q = \operatorname{diag}(1, 0.1, 10, 1, 10, 1)$, $R = 0.01$ and no discount, with gain $K_L$. Let
$P$ be the solution of $L^\top P L - P = -I$, with $L = A + BK_L$. With the linearized dynamics, $x^\top P x$
decreases at each step. Let $c$ be the largest level such that, in $E = \{x : x^\top P x \le c\}$, the force that
the LQR asks for does not exceed the maximum of the problem, $|K_L x| \le 60$, the same one that the grid has. In
other words, in $E$ the LQR does not saturate. That level is $c = 60^2/(K_L P^{-1} K_L^\top) = 33.1$. The hybrid
controller does not switch when the state enters $E$, but at half that level. It uses dynamic programming until the
state first enters $\{x^\top P x \le c/2\}$, and the LQR from then on, as in~\citet{dolgov2023data}. The factor
$1/2$ leaves a margin in case, after the switch, the state moves away from the equilibrium before converging
(Section~\ref{sec:cart_ell}).

\subsubsection{Spectrum of the Dynamic Programming Policy}\label{sec:cart_spec}

There is a single force, so the policy gives one number at each state. To read the axis gain we look at that number
at six states: the points $\delta_i e_i$, one cell from the origin along each coordinate, where $\delta_i$ is the
side of the cell in coordinate $i$. Each of them gives one component of the gain,
$\hat K_i = \pi(\delta_i e_i)/\delta_i$. Measured in action steps, $\Delta u = 3$, the force at $\delta_i e_i$ is
$0$, $-1$, $20$, $10$, $-20$ and $-20$ for $x_c$, $\dot x_c$, $\theta_1$, $\omega_1$, $\theta_2$ and $\omega_2$, in
that order. At $-\delta_i e_i$ it is the opposite, and at the origin it is zero. Three of those forces are $\pm 20$,
measured in steps, that is, $\pm 60$ in actual force, the maximum. One cell from the equilibrium in $\theta_1$,
$\theta_2$ or $\omega_2$, the policy already pushes with full force. Measured in cells and in action steps, the gain
is then the row $\hat K = (0, -1, 20, 10, -20, -20)$, and near the origin the closed loop is
$x_{t+1} \approx (A + B\hat K)\, x_t$, where $B$, of size $6 \times 1$, says how the force acts on each coordinate.
The hypotheses of Theorem~\ref{thm:localcrit} then hold. Figure~\ref{fig:espectro} shows the six eigenvalues of
$A + B\hat K$: $0.103$, $0.924 \pm 0.082\,i$, $1$ and $1.000008 \pm 0.0314\,i$, this last pair of modulus $1.0005$.
The eigenvalue $1$ comes from the cart position. One cell from the origin in $x_c$ the action is zero, and since
$x_c$ does not affect the other coordinates, $e_1$ is an eigenvector of $A + B\hat K$ with eigenvalue $1$. That
mode is not corrected within one cell, but it is not the one that makes the origin unstable. The one that does is
the pair of modulus $1.0005 > 1$ (Theorem~\ref{thm:localcrit}).
The instability does not come from the policy pushing with full force one cell from the equilibrium. The LQR, which
stabilizes, asks for even more, $-30$ steps in $\theta_2$. It is a slow oscillation, with a period of about $4$~s,
that grows by $0.05\%$ per step. It comes from the components in the angular velocities. If that of
$\omega_1$, $10$ steps, is replaced by that of the LQR, $5$, the pair ends up inside the unit circle, with
modulus $0.9987$.

\begin{figure}[H]
\centering
% English copy of sec6_es/fig_espectro.tex (2026-12-02): same data, only the labels are translated. If the figure is
% regenerated or edited, change both files.
% Generado el 2026-12-01 desde udesa ~/grid_check_juan/exp5/spectrum.npz (exp5.py, mkfig.py).
\begin{tikzpicture}
\begin{groupplot}[group style={group size=2 by 1, horizontal sep=1.6cm}, scale only axis, width=0.36\linewidth,
  height=0.36\linewidth, tick label style={font=\scriptsize}, label style={font=\footnotesize},
  xlabel={real part}, grid=major, major grid style={line width=0.2pt, draw=black!15}]
\nextgroupplot[xmin=-1.25, xmax=1.25, ymin=-1.25, ymax=1.25, ylabel={imaginary part}, title={\footnotesize the six eigenvalues}]
  \addplot[black!60, domain=0:360, samples=181, line width=0.5pt] ({cos(x)},{sin(x)});
  \draw[black!40, line width=0.4pt] (axis cs:0.985,-0.045) rectangle (axis cs:1.015,0.045);
  \addplot[only marks, mark=*, mark size=1.4pt, blue!60!black] coordinates {(0.102619,0.000000) (0.923683,0.081553) (0.923683,-0.081553) (1.000000,0.000000) (1.000008,0.031437) (1.000008,-0.031437)};
\nextgroupplot[xmin=0.985, xmax=1.015, ymin=-0.045, ymax=0.045, xtick={0.99,1,1.01}, xticklabels={0.99,1,1.01},
  ytick={-0.03,0,0.03}, yticklabels={$-0.03$,0,0.03}, scaled ticks=false, title={\footnotesize detail near $1$}]
  \addplot[black!60, domain=-3:3, samples=61, line width=0.5pt] ({cos(x)},{sin(x)});
  \addplot[only marks, mark=*, mark size=1.6pt, blue!60!black] coordinates {(1.000000,0.000000) (1.000008,0.031437) (1.000008,-0.031437)};
  \node[font=\scriptsize, anchor=west] at (axis cs:1.0012,0.0314) {$1.000008 \pm 0.0314\,i$};
  \node[font=\scriptsize, anchor=north west] at (axis cs:1.0005,-0.003) {$1$};
\end{groupplot}
\end{tikzpicture}
\caption{Double pendulum on a cart. Eigenvalues of $A + B\hat K$, with $\hat K$ read from the policy at the points
$\pm\delta_i e_i$, and the unit circle. Left: all six. Right: detail of the marked rectangle, with the
eigenvalue $1$ and the pair of modulus $1.0005$.}
\label{fig:espectro}
\end{figure}
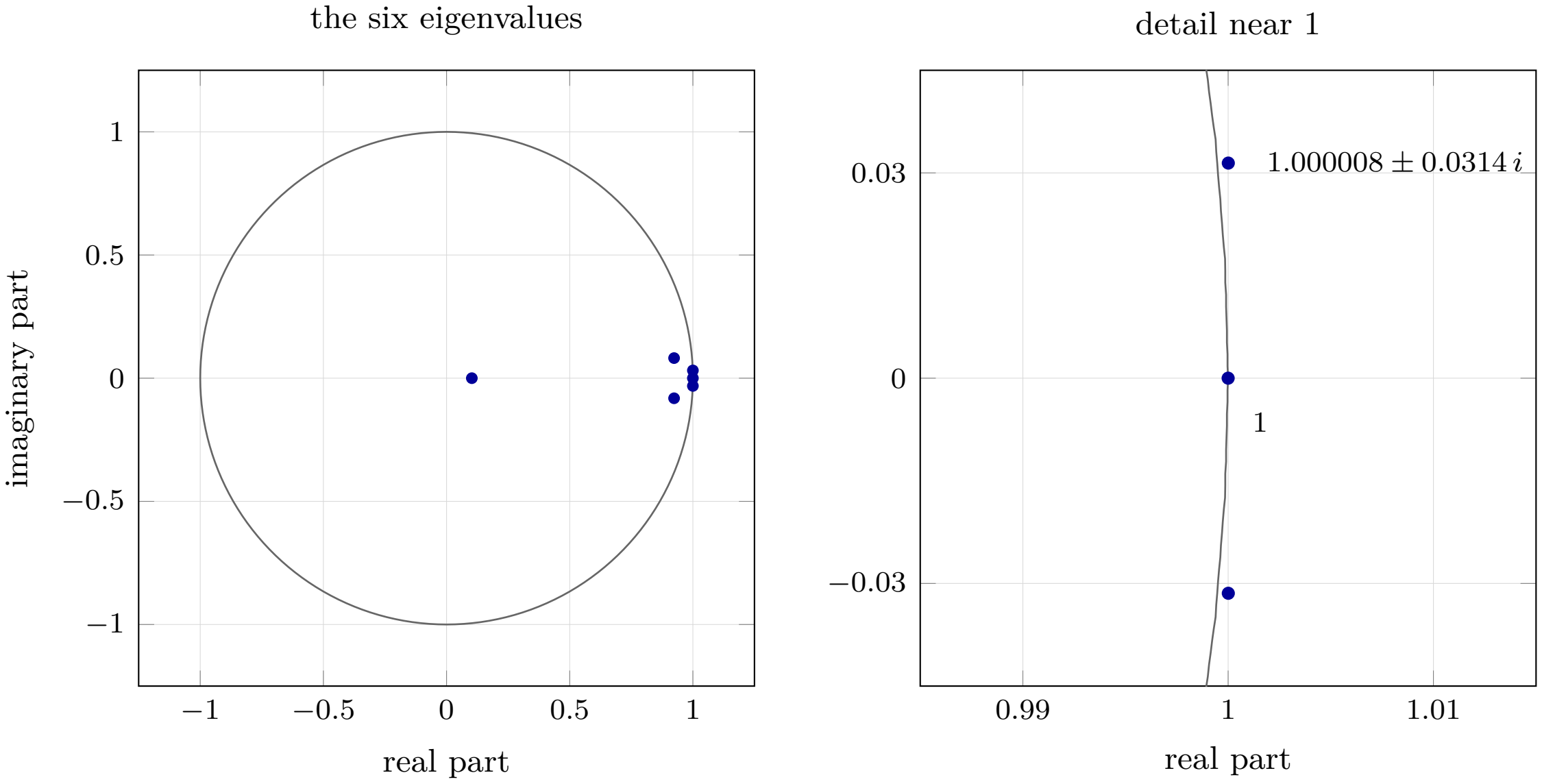

The pair of modulus $1.0005$ is very close to the unit circle, so we check that it is not outside because of a
numerical error. There are two possible sources. The first is $A$ and $B$, which we obtain by finite differences of
the Euler step. With increments of $10^{-4}$, $10^{-5}$, $10^{-6}$ and $10^{-7}$ the moduli of the eigenvalues agree
to seven digits. The second is $\hat K$, which we read from the policy table, stored in single precision. The
actions at $\pm\delta_i e_i$ differ from integer multiples of $\Delta u$ by at most $1.3 \times 10^{-6}\,\Delta u$,
and if they are rounded to those integers the modulus is still $1.0005019$. Measuring the state in cells or in
physical units makes no difference either, because the two closed-loop matrices are similar and have the same
eigenvalues.

\subsubsection{Dynamic Programming Alone and With the Switch to the LQR}\label{sec:cart_hyb}

We simulate $200$ episodes of $60$~s ($3000$ steps), from both pendulums down with the cart at the center and at
rest, plus a uniform perturbation in $[-0.05, 0.05]$ in each coordinate, with a fixed seed. Each episode is
simulated with dynamic programming alone and with the hybrid controller, from the same initial state. Up to the
switch the two simulations coincide. An episode fails if the cart leaves the track, $|x_c| > 2.5$.
Table~\ref{tab:carro} summarizes the results.

\begin{table}[H]
\centering
\small
\renewcommand{\arraystretch}{0.9}
\begin{tabular}{lccc}
\toprule
\emph{(a) The $200$ episodes} & episodes & \% & \\
\midrule
the cart leaves the track & $8$ & $4.0$ & \\
does not reach $\{x^\top P x \le c/2\}$ in $60$~s & $15$ & $7.5$ & \\
reaches $\{x^\top P x \le c/2\}$ & $177$ & $88.5$ & \\
\midrule
\emph{(b) The $177$ that reach it: times (s)} & median & first quartile & third quartile \\
\midrule
first time with $|\theta_1|, |\theta_2| < 0.1$ & $1.9$ & $1.4$ & $4.6$ \\
arrival at $\{x^\top P x \le c/2\}$ & $13.1$ & $2.2$ & $26.2$ \\
\midrule
\emph{(c) The $177$ that reach it} & \shortstack{dynamic programming\\alone} & \shortstack{with the switch\\to the LQR} & \\
\midrule
converge to $\|x\| < 10^{-3}$ & $0$ & $177$ & \\
$|x_c|$ at the end (m) & $0.16$ & $< 10^{-13}$ & \\
$\max(|\theta_1|, |\theta_2|)$ at the end (rad) & $2.6 \times 10^{-3}$ & $< 10^{-13}$ & \\
$\max(|\dot x_c|, |\omega_1|, |\omega_2|)$ at the end & $0.017$ & $< 10^{-13}$ & \\
$\int u^2\,dt$ over the $10$~s after the arrival & $0.58$ & $0.39$ & \\
\bottomrule
\end{tabular}
\caption{Double pendulum on a cart, $200$ episodes of $60$~s. (a)~Outcome of the swing-up, which is the same with
both controllers. (b)~Times, common to both controllers. (c)~Number of episodes that converge, and median of the
state at the end of the $60$~s (the velocities in m/s and rad/s) and of the control effort, with each controller.
The effort is computed over the $173$ episodes that arrive before $50$~s.}
\label{tab:carro}
\end{table}

Dynamic programming swings the pendulums up and reaches the switching ellipsoid in $177$ of the $200$ episodes
($88.5\%$, with a $95\%$ Wilson confidence interval of $[83\%, 92\%]$). In the remaining $23$ the pendulums get to the top at some point, except in one, but the
state does not enter the ellipsoid: $8$ times the cart leaves the track, in $5$ episodes the pendulums are up at
$60$~s with the cart far from the center ($|x_c|$ between $0.56$ and $1.01$, whereas with the pendulums up and at
rest the ellipsoid admits up to $0.40$), and in $10$ they are not up.

In the $177$ episodes that arrive, dynamic programming alone does not lose the pendulums, which at $60$~s
are within $0.01$~rad of the vertical, but the cart ends up almost still, with a median speed of $0.017$, at a distance from the center of
$0.16$, of the order of one cell ($0.21$), and no episode converges. With the switch to the LQR all $177$ converge,
and with less control effort than dynamic programming alone over the $10$~s after the arrival (median $0.39$
against $0.58$), so the stabilization is not obtained by pushing harder. The switch does not change the success
rate of the swing-up, which is the same by construction, but the final stabilization.

The two angles are within $0.1$~rad of the vertical for the first time at a median of $1.9$~s, but the
state enters the ellipsoid at a median of $13.1$~s, and in some episodes after $50$~s. In $97$ of the $177$
episodes the pendulums fall again at least once before the arrival, with some angle above $1$~rad (median $1$ fall,
maximum $12$), and the policy swings them up again. The last stretch, from the moment the two angles stay within
$0.1$~rad until the arrival, lasts $1.0$~s in the median. Figure~\ref{fig:episodios} shows three episodes, with the
switch near the first quartile, the median and the third quartile of the arrival times.

\begin{figure}[H]
\centering
\input{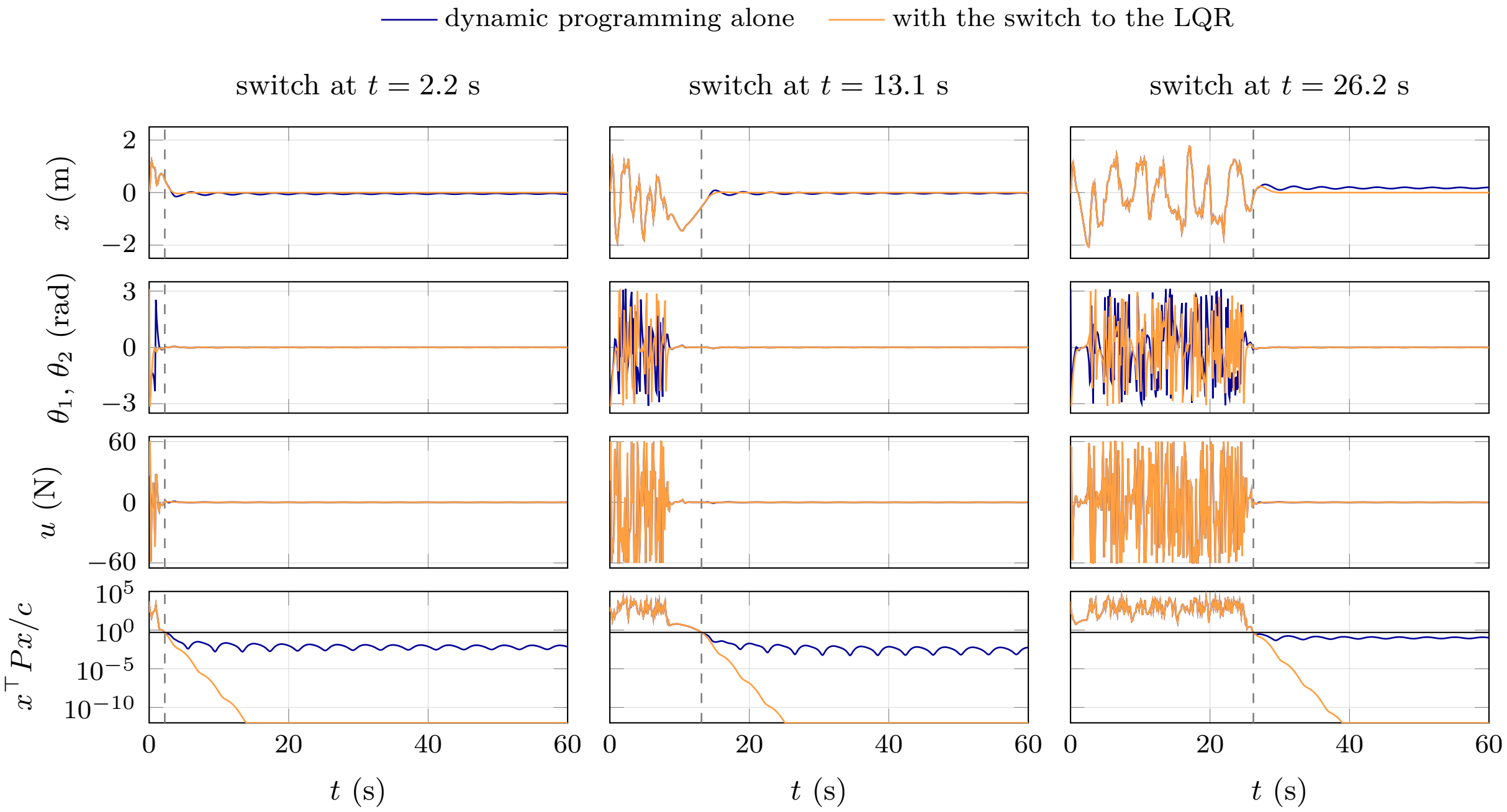}
\caption{Double pendulum on a cart, three episodes. From top to bottom: cart position, angles, force, and
$x^\top P x / c$ on a logarithmic scale, with the line at $1/2$. The dashed line marks the switch, and up to it the
two simulations coincide. The angles, $\theta_1$ in blue and $\theta_2$ in orange, are those of dynamic programming
alone. With the switch to the LQR they are the same up to the switch, and after it, at this scale, they cannot be
told apart from zero.}
\label{fig:episodios}
\end{figure}

\subsubsection{The Switching Ellipsoid}\label{sec:cart_ell}

That the LQR does not saturate in $E$ does not imply that $E$ is invariant for the nonlinear dynamics. We test it
numerically. We take $1000$ random states on the boundary of $\{x^\top P x = c/2\}$, where the switch takes place,
and another $1000$ on the boundary of $E$, and we simulate them for $30$~s with the LQR saturated at $|u| \le 60$,
with the nonlinear dynamics and with the linearized one (Table~\ref{tab:elipsoide}).

\begin{table}[H]
\centering
\small
\renewcommand{\arraystretch}{0.9}
\begin{tabular}{llcccc}
\toprule
dynamics & initial states on & \shortstack{stay in the\\starting ellipsoid} & \shortstack{worst $x^\top P x / c$\\reached} & saturate & converge \\
\midrule
linearized & $x^\top P x = c/2$ & $1000$ & $0.5$ & $0$ & $1000$ \\
           & $x^\top P x = c$   & $1000$ & $1$   & $0$ & $1000$ \\
nonlinear  & $x^\top P x = c/2$ & $872$ & $1.19$ & $0$ & $1000$ \\
           & $x^\top P x = c$   & $758$ & $1.6 \times 10^4$ & $10$ & $990$ \\
\bottomrule
\end{tabular}
\caption{Double pendulum on a cart. Simulation of $30$~s with the LQR from $1000$ random states on the boundary of
each ellipsoid: the switching one, $x^\top P x = c/2$, and that of $E = \{x : x^\top P x \le c\}$, the largest one
in which the LQR does not saturate, with $c = 33.1$. For each of them, how many have $x^\top P x$ less than or equal
to its initial value during the whole simulation, the largest value of $x^\top P x / c$ reached by any of them
($1$ is the boundary of $E$), how many saturate the force, and how many converge to $\|x\| < 10^{-3}$. The $10$
that saturate from $x^\top P x = c$ are the same ones in which the cart leaves the track, and the value
$1.6 \times 10^4$ is that of one of them. Among those in which it does not, the largest is $10.7$.}
\label{tab:elipsoide}
\end{table}

With the linearized dynamics $x^\top P x$ decreases at each step, as it must by the choice of $P$. With the
nonlinear one it does not. From the boundary of the switching ellipsoid, $128$ of the $1000$ states leave it, and
one of them reaches $x^\top P x = 1.19\,c$, outside even $E$. None saturates and all of them converge. From the
boundary of $E$, $10$ of the $1000$ saturate the force and the cart leaves the track. So neither $E$ nor its half
is invariant for the nonlinear system. Switching at $c/2$ and not at $c$ leaves a margin that, in these tests and
in the $177$ episodes, was enough for the LQR to stabilize every time. These are numerical tests, not a
certification of invariance. Finding a region that is in fact invariant for the nonlinear system is not the aim of
this experiment, which is to show that the hybrid controller stabilizes a chaotic system of six dimensions. A
possible way to find one is the argument of Theorem~\ref{thm:localcrit}, applied to the LQR. With $u = K_L x$ and
the remainder $h$ of Remark~\ref{rem:h}, the closed loop is $x_{t+1} = L x_t + h(x_t, K_L x_t)$, and since
$L^\top P L - P = -I$, the Lyapunov function $\mathcal L(x) = x^\top P x$ satisfies, as in the proof of
Theorem~\ref{thm:localcrit},
\[
\mathcal L(x_{t+1}) - \mathcal L(x_t) = -|x_t|^2 + 2\,(L x_t)^\top P\, h + h^\top P\, h, \qquad h = h(x_t, K_L x_t).
\]
If $f$ is twice differentiable with bounded second derivatives, the remainder satisfies
$|h(x, K_L x)| \le \beta |x|^2$ near the origin, with an explicit $\beta$. The last two terms are then of order
$|x|^3$, and the difference is negative on a ball $0 < |x| < r$, for some $r > 0$. Every set
$\{x^\top P x \le c'\}$ contained in that ball and in $E$ is invariant, the LQR does not saturate in it and the
state converges to the equilibrium, so switching at that level is safe. A bound of this kind may be conservative,
with $c'$ much smaller than $c/2$. This is left as future work.

}
\section{Conclusion}\label{sec:conclusion}

Near an unstable equilibrium, the policy of grid-based dynamic programming is, to first order, a linear feedback with
the axis gain, and $\rho(A + B\hat K^\delta)$ decides its stability (Theorem~\ref{thm:localcrit}). Under refinement
with the action step proportional to the cell, and a nondegeneracy condition, this gain becomes fixed at that of a
limit problem that depends on the dynamics only through the linearization and need not be the LQR gain. If the
closed loop with it is unstable, no sufficiently fine grid stabilizes the equilibrium (Theorem~\ref{thm:refine} and
Corollary~\ref{cor:gain}).

The experiments illustrate both results. On the double pendulum the observed gain leaves the state a few cells
from the origin, while with small action steps the rounded LQR gain stabilizes it. On the double pendulum on a cart,
dynamic programming swings the pendulums up and keeps them near the vertical, but does not reach the equilibrium. The
criterion is read from the table itself, so it is checked on the same table one wants to certify, and if
$\rho(A + B\hat K) > 1$ it is better to switch to an LQR near the equilibrium than to refine.

Theorem~\ref{thm:refine} is proven for a quadratic cost and an action step proportional to the cell. Extending it to
non-quadratic rewards and fixed action steps, as in the swing-up of the double pendulum on a cart, and characterizing
when the gain of the limit problem stabilizes the equilibrium remain open.

\bibliographystyle{plainnat}
\bibliography{notas}

\appendix
\section{Proof of the Local Criterion}\label{app:local}

This appendix proves Theorem~\ref{thm:localcrit} and Lemma~\ref{lem:unstable}. Since
\hyperlink{hyp:H}{(H$_f$)} does not require $f$ to be continuous away from the origin, the closed loop $\varphi$ need
not be continuous, and the proof uses only $g = o(|x|)$. Besides the norms of Section~\ref{sec:framework}, $|L|$
denotes the norm of a matrix $L$ induced by the Euclidean norm.

\begin{proof}[Proof of Theorem~\ref{thm:localcrit}]
By Lemma~\ref{lem:locallin}, for $\|x\| \le \delta$, the closed loop is $\varphi(x) = f(x,\pi(x)) = Lx + g(x)$
with $g(x) = B\,N(x) + h(x,\pi(x))$, and $|N(x)| \le C_N\|x\|^2/\delta^2 \le C_N\|x\|/\delta$. Since $\|v\| \le |v|$
for every vector $v$ and $\|\hat K^\delta x\| \le \|\hat K^\delta\|\,\|x\|$, this gives $\|\pi(x)\| \le c\,\|x\|$ with
$c = \|\hat K^\delta\| + C_N/\delta$. By~\eqref{eq:h}, given $\varepsilon$, $\|h(x,\pi(x))\| \le \varepsilon(1 + c)\|x\|$
if $(1 + c)\|x\| \le r(\varepsilon)$. Since all norms on $\R^d$ are equivalent, $g(x) = o(|x|)$, that is, for every
$\epsilon > 0$ there is an $r_\epsilon \in (0,\delta]$ with $|g(x)| \le \epsilon|x|$ if $|x| \le r_\epsilon$; since
$\|x\| \le |x|$, the ball $|x| \le r_\epsilon$ lies in the region $\|x\| \le \delta$ of Lemma~\ref{lem:locallin}.

\emph{(a) If $\rho(L) < 1$.} The series $P = \sum_{j \ge 0} (L^\top)^j L^j$ converges and satisfies
$L^\top P L - P = -I$. Moreover $P \succeq I$, so $P \succ 0$. Let $a$ and $b$ be the smallest and the largest
eigenvalues of $P$ ($1 \le a \le b$), and let $\mathcal L(x) = x^\top P x$, so that $a|x|^2 \le \mathcal L(x) \le b|x|^2$.
We show that, near the origin, the energy $\mathcal L$ decreases at each step by a fixed proportion, and that the
trajectories that start nearby do not leave the region where this holds.
\begin{enumerate}
  \item[1.] We compare the energy of $x$ with that of the next state, $\varphi(x) = Lx + g(x)$. Expanding
        $\mathcal L(Lx + g)$ and using $x^\top L^\top P L x = \mathcal L(x) - |x|^2$, for $|x| \le r_\epsilon$,
        \[
          \mathcal L(\varphi(x)) - \mathcal L(x) = -|x|^2 + 2x^\top L^\top P g(x) + g(x)^\top P g(x)
          \le -|x|^2 + \big(2|L|\,b\,\epsilon + b\,\epsilon^2\big)|x|^2 .
        \]
  \item[2.] Since $2|L|\,b\,\epsilon + b\,\epsilon^2$ tends to $0$ as $\epsilon \to 0$, we can fix an $\epsilon$ with
        $2|L|\,b\,\epsilon + b\,\epsilon^2 \le 1/2$, and let $r = r_\epsilon$. For $|x| \le r$, the decrease $-|x|^2$ loses
        at most half: $\mathcal L(\varphi(x)) - \mathcal L(x) \le -\tfrac12 |x|^2$. A smaller $\epsilon$ would give a
        smaller ball, so the result is local.
  \item[3.] Step 2 measures the decrease with $|x|^2$; for the energy to fall geometrically, it has to be measured
        with the energy itself. Since $|x|^2 \ge \mathcal L(x)/b$, for $|x| \le r$,
        \[
          \mathcal L(\varphi(x)) \le \mathcal L(x) - \tfrac12|x|^2 \le \mathcal L(x) - \frac{\mathcal L(x)}{2b}
          = q\,\mathcal L(x),\qquad q = 1 - \frac{1}{2b} \in [0,1),
        \]
        that is, at each step the energy is multiplied by at most $q$.
  \item[4.] Let $|x_0| \le r\sqrt{a/b}$. Then $\mathcal L(x_0) \le b|x_0|^2 \le a r^2$. If $\mathcal L(x_t) \le a r^2$,
        then $|x_t| \le r$, because $a|x_t|^2 \le \mathcal L(x_t)$, step 3 applies, and
        $\mathcal L(x_{t+1}) \le \mathcal L(x_t) \le a r^2$. By induction, $|x_t| \le r \le \delta$ for every $t$, so the
        trajectory does not leave the region of Lemma~\ref{lem:locallin}, nor the box.
\end{enumerate}
By steps 3 and 4, $\mathcal L(x_t) \le q^t\,\mathcal L(x_0)$, and then
\[
  |x_t| \le \sqrt{\mathcal L(x_t)/a} \le \sqrt{b/a}\;\big(\sqrt q\,\big)^t\,|x_0| .
\]
Every trajectory that starts at distance less than $r\sqrt{a/b}$ from the origin stays at distance at most
$\sqrt{b/a}\,|x_0|$ and converges to the origin geometrically, with ratio $\sqrt q < 1$.

\emph{(b) If $\rho(L) > 1$.} This is Lemma~\ref{lem:unstable}, proved next.
\end{proof}

\begin{proof}[Proof of Lemma~\ref{lem:unstable}]
If $L$ has an eigenvalue of modulus greater than $1$, there is a direction that is stretched at every step. The
remainder $g$ is too small to stop it, so a trajectory that starts in that direction, however close to the origin,
ends up moving away.
\begin{enumerate}
  \item[1.] Let $E_u$ be the sum of the (real) generalized eigenspaces of $L$ for the eigenvalues
of modulus greater than $1$, and $E_s$ that of the others. Both are invariant and $\R^d = E_u \oplus E_s$. In these
coordinates, $x = (y_u, y_s)$ and $L = \operatorname{diag}(L_u, L_s)$. $E_u \ne \{0\}$ because $\rho(L) > 1$, and $L_u$ is
invertible. Let $a > 1$ be the smallest modulus of the eigenvalues of $L_u$, and let $\alpha = 1 + 2(a-1)/3$ and
$\beta = 1 + (a-1)/3$, so that $1 < \beta < \alpha < a$.
  \item[2.] If a matrix $T$ has $\rho(T) < \varrho$, there is a $C$ with $\|T^t\| \le C\varrho^t$, and the norm
$\|z\|_T = \sup_{t \ge 0}\varrho^{-t}\|T^tz\|$ satisfies $\|Tz\|_T \le \varrho\|z\|_T$. Since $\rho(L_s) \le 1 < \beta$,
there is a norm $|\cdot|_s$ on $E_s$ with $|L_s w|_s \le \beta|w|_s$. Since $\rho(L_u^{-1}) = 1/a < 1/\alpha$, there is a
norm $|\cdot|_u$ on $E_u$ with $|L_u^{-1}z|_u \le |z|_u/\alpha$, that is, $|L_u z|_u \ge \alpha|z|_u$. On $\R^d$ we use
$|x|_\diamond = \max(|y_u|_u, |y_s|_s)$, and we write $g = (g_u, g_s)$.
  \item[3.] Let $\epsilon = (\alpha - \beta)/2$. Since the norms on $\R^d$ are
equivalent, there is an $r > 0$ such that $|g_u(x)|_u \le \epsilon|x|_\diamond$ and $|g_s(x)|_s \le \epsilon|x|_\diamond$ if
$|x|_\diamond \le r$, and, making $r$ smaller, this ball lies in the domain of $\varphi$.
  \item[4.] Let $\mathcal C = \{x : |y_s|_s \le |y_u|_u\}$. If $x \in \mathcal C$
and $|x|_\diamond \le r$, then $|x|_\diamond = |y_u|_u$, and $x^+ = \varphi(x)$ satisfies
\[
  |y_u^+|_u \ge |L_u y_u|_u - |g_u(x)|_u \ge (\alpha - \epsilon)\,|y_u|_u,\qquad
  |y_s^+|_s \le \beta|y_s|_s + \epsilon|y_u|_u \le (\beta + \epsilon)\,|y_u|_u .
\]
With $\theta = (\alpha + \beta)/2 > 1$, $\alpha - \epsilon = \beta + \epsilon = \theta$. Then
$|y_s^+|_s \le \theta|y_u|_u \le |y_u^+|_u$, so $x^+ \in \mathcal C$, and $|y_u^+|_u \ge \theta\,|y_u|_u$.
\end{enumerate}
Let $x_0 = (z, 0)$ with $z \in E_u$, $z \ne 0$, as small as desired. It lies in $\mathcal C$, and as
long as the trajectory stays in the ball $|x|_\diamond \le r$, it stays in $\mathcal C$ and $|y_u(t)|_u \ge \theta^t|z|_u$.
Since $\theta > 1$, at some $t$, $|x_t|_\diamond > r$.
\end{proof}

\section{The Two Bounds Behind Lemma~\ref{lem:conv}}\label{app:bounds}

The two lemmas below are the upper and lower bounds used in the proof of Lemma~\ref{lem:conv}.

\begin{lem}\label{lem:upper}
For every $k$, $\limsup_{M\to\infty} U_M(k) \le U_\infty(k)$.
\end{lem}

\begin{proof}
\emph{$\pi_\infty$ is optimal.} By Lemma~\ref{lem:cand}, the minimum of $H_\infty(k,\cdot)$ is attained, and
$\pi_\infty(k)$ is an action that attains it. By Lemma~\ref{lem:costs}~(ii) and its proof, $\pi_\infty$ is optimal, so
its cost from each $k$ is $U_\infty(k)$, and since the costs are nonnegative, its cost over $N$ steps is at most
$U_\infty(k)$ for every $N$.

For large $M$, the trajectories of $N$ steps stay in a fixed finite set. Fix $k$ and a horizon $N$. Let $S_0 = \{k\}$
and, for $t < N$,
\[
  S_{t+1} = \big\{k' \in \Z^d : \|k' - (Ak'' + B\pi_\infty(k''))\| \le 2 \text{ for some } k'' \in S_t\big\}.
\]
These sets do not depend on $M$ and are finite, because each point of $S_t$ contributes at most $5^d$ points to
$S_{t+1}$. By Lemma~\ref{lem:cells}, for large $M$, $\|e_M(k'',\pi_\infty(k''))\| \le 1$ for all $k''$ in
$S_0 \cup \dots \cup S_{N-1}$, which are finitely many. Since the corners of the cell containing $\eta$ are at distance
at most $1$ from $\eta$, the corners of $\eta_M(k'',\pi_\infty(k''))$ are at distance at most $2$ from
$Ak'' + B\pi_\infty(k'')$, that is, in $S_{t+1}$ if $k'' \in S_t$. In $P_\infty$ there is no error, and they are at
distance at most $1$. By induction on $t$, the trajectories of $\pi_\infty$ from $k$, in $P_M$ and in $P_\infty$,
satisfy $k_t \in S_t$ for $t \le N$.

For large $M$, moreover, at every $k'$ of $S_0 \cup \dots \cup S_{N-1}$, which are finitely many, the action
$\pi_\infty(k')$ is in the list of actions of $P_M$, because the list grows with $M$, and its successor
$\eta_M(k',\pi_\infty(k'))$ is in the box, because the box also grows with $M$. Then, by Lemma~\ref{lem:costs}~(ii),
$U_M(k') \le H_M(k',\pi_\infty(k'))$:
\[
  U_M(k') \le c\big(k',\pi_\infty(k')\big) + \gamma\sum_{k''}\lambda^1_{k''}\big(\eta_M(k',\pi_\infty(k'))\big)\,U_M(k'').
\]
We abbreviate
$c(k_t) = c(k_t,\pi_\infty(k_t))$ and $\lambda(k_t \to k_{t+1}) = \lambda^1_{k_{t+1}}\big(\eta_M(k_t,\pi_\infty(k_t))\big)$,
the weight of jumping from $k_t$ to $k_{t+1}$. It is $0$ if $k_{t+1}$ is not a corner of the cell containing the
successor of $k_t$, and those corners are in $S_{t+1}$, so the sums over $k_{t+1}$ are taken over $S_{t+1}$. At
$k_0 = k$, the inequality reads
\[
  U_M(k_0) \le c(k_0) + \gamma\sum_{k_1}\lambda(k_0 \to k_1)\,U_M(k_1).
\]
For each $k_1$,
\[
  U_M(k_1) \le c(k_1) + \gamma\sum_{k_2}\lambda(k_1 \to k_2)\,U_M(k_2),
\]
and since the weights are nonnegative, this can be substituted inside the previous sum,
\[
  U_M(k_0) \le c(k_0) + \gamma\sum_{k_1}\lambda(k_0 \to k_1)\,c(k_1)
  + \gamma^2\sum_{k_1}\sum_{k_2}\lambda(k_0 \to k_1)\,\lambda(k_1 \to k_2)\,U_M(k_2).
\]
The weights of each jump add up to $1$, so
\begin{align*}
  c(k_0) &= \sum_{k_1}\sum_{k_2}\lambda(k_0 \to k_1)\,\lambda(k_1 \to k_2)\,c(k_0),\\
  \sum_{k_1}\lambda(k_0 \to k_1)\,c(k_1) &= \sum_{k_1}\sum_{k_2}\lambda(k_0 \to k_1)\,\lambda(k_1 \to k_2)\,c(k_1),
\end{align*}
and the three terms fall under the same sum,
\[
  U_M(k_0) \le \sum_{k_1}\sum_{k_2}\lambda(k_0 \to k_1)\,\lambda(k_1 \to k_2)\,
  \big(c(k_0) + \gamma\,c(k_1) + \gamma^2\,U_M(k_2)\big).
\]
Each time the inequality is applied at the last state, a jump is added, with its weight and its cost. Applying it up
to $k_{N-1}$, the sum runs over the trajectories $\tau = (k_0,\dots,k_N)$ of $\mathcal T = S_0 \times \dots \times S_N$,
with
\[
  p_M(\tau) = \prod_{t<N}\lambda(k_t \to k_{t+1}),\qquad C(\tau) = \sum_{t<N}\gamma^t c(k_t).
\]
$p_M(\tau)$ is the probability of following $\tau$ when playing $\pi_\infty$ in $P_M$. For large $M$, moreover,
$M \ge M_1(k_N)$ for all $k_N$ in $S_N$, which are finitely many, so by Lemma~\ref{lem:ceiling}, $U_M(k_N) \le b(k_N)$,
and
\[
  U_M(k) \le \sum_{\tau\in\mathcal T} p_M(\tau)\big(C(\tau) + \gamma^N U_M(k_N)\big)
  \le \sum_{\tau\in\mathcal T} p_M(\tau)\big(C(\tau) + \gamma^N b(k_N)\big).
\]
Let $p_\infty(\tau)$ be the same as $p_M(\tau)$, with $Ak_t + B\pi_\infty(k_t)$ in place of $\eta_M(k_t,\pi_\infty(k_t))$.

The sum is finite, and since $\lambda^1_{k'}$ is continuous and $\eta_M(k_t,\pi_\infty(k_t)) \to Ak_t + B\pi_\infty(k_t)$,
each $p_M(\tau)$ tends to $p_\infty(\tau)$. The $p_\infty(\tau)$ add up to $1$, and
$\sum_\tau p_\infty(\tau)\,C(\tau)$ is the cost of $\pi_\infty$ over $N$ steps in $P_\infty$, which is at most
$U_\infty(k)$. Then, with $b(k_N) = \beta(1 + \|k_N\|^2)$,
\[
  \limsup_{M\to\infty}U_M(k) \le \sum_{\tau\in\mathcal T} p_\infty(\tau)\big(C(\tau) + \gamma^N b(k_N)\big)
  \le U_\infty(k) + \beta\gamma^N + \beta\gamma^N\sum_{\tau\in\mathcal T} p_\infty(\tau)\,\|k_N\|^2.
\]

This inequality holds for every $N$, and its left-hand side does not depend on $N$, so in particular it holds in the
limit $N \to \infty$ of the right-hand side. There $\beta\gamma^N \to 0$, because $\gamma < 1$. For the last term, let
$\lambda_Q > 0$ be the smallest eigenvalue of $Q$. Since
$c(k_N) \ge k_N^\top Q k_N \ge \lambda_Q|k_N|^2 \ge \lambda_Q\|k_N\|^2$,
\[
  \beta\gamma^N\sum_{\tau\in\mathcal T} p_\infty(\tau)\,\|k_N\|^2 \le \frac{\beta}{\lambda_Q}\,\gamma^N a_N,\qquad
  a_N = \sum_{\tau\in\mathcal T} p_\infty(\tau)\,c(k_N),
\]
where $a_N$ is the expected cost of step $N$ of $\pi_\infty$ in $P_\infty$. The series $\sum_N \gamma^N a_N$ is the cost
of $\pi_\infty$, which is $U_\infty(k) < \infty$, so its terms $\gamma^N a_N$ tend to $0$. Then the right-hand side
tends to $U_\infty(k)$, and $\limsup_M U_M(k) \le U_\infty(k)$.
\end{proof}

\begin{lem}\label{lem:lower}
For every $k$, $\liminf_{M\to\infty} U_M(k) \ge U_\infty(k)$.
\end{lem}

\begin{proof}
By Lemma~\ref{lem:ceiling}, for each $k$ there is an $M_1(k)$ such that $0 \le U_M(k) \le b(k)$ for $M \ge M_1(k)$.
The lower bound, $0$, comes from Lemma~\ref{lem:costs}~(iii), because the costs and the penalty are nonnegative. Fix
then a state $k_\star$. The sequence $U_M(k_\star)$ is bounded, its $\liminf$ is finite, and there is a subsequence of
$M$ along which $U_M(k_\star)$ tends to it. At each $k$, the sequence $U_M(k)$ is also bounded, so from any subsequence
one can extract another along which it converges. Since $\Z^d$ is countable, $\Z^d = \{k^{(1)}, k^{(2)}, \dots\}$,
from the previous subsequence we extract one along which $U_M(k^{(1)})$ converges, from that one another along which
$U_M(k^{(2)})$ converges, and so on. The diagonal sequence, whose term $j$ is term $j$ of subsequence $j$, lies in each
of them except for finitely many terms, so along it $U_M(k) \to \bar U(k)$ for every $k$. Moreover, $0 \le \bar U \le b$,
and $\bar U(k_\star) = \liminf_M U_M(k_\star)$.

Fix $k$. For large $M$, the minimum of the Bellman equation of $P_M$ at $k$ is sought in $F(k)$
(Lemma~\ref{lem:cand}), those actions are in the list, and their successors are in the box, so
\[
  U_M(k) = \min_{u \in F(k)} \Big(c(k,u) + \gamma\sum_{k'}\lambda^1_{k'}\big(\eta_M(k,u)\big)\,U_M(k')\Big).
\]
For large $M$, $\|\eta_M(k,u) - (Ak + Bu)\| \le 1$ for the finitely many $u \in F(k)$, so the sum runs over the finite
set of the $k'$ at distance at most $2$ from some $Ak + Bu$, and each weight tends to $\lambda^1_{k'}(Ak + Bu)$. It is
a finite minimum of finite sums, and in the limit,
\[
  \bar U(k) = \min_{u \in F(k)} \Big(c(k,u) + \gamma\sum_{k'}\lambda^1_{k'}(Ak + Bu)\,\bar U(k')\Big).
\]
The actions outside $F(k)$ do not change the minimum, because for them the expression in parentheses is at least
$u^\top R u > b(k) \ge \bar U(k)$. Hence $\bar U$ satisfies the Bellman equation of $P_\infty$. Let $\bar\mu$ be a
policy that attains the minimum, which exists because $F(k)$ is finite. For a trajectory $\tau = (k_0,\dots,k_N)$ with
$k_0 = k$, let
\[
  \bar p(\tau) = \prod_{t<N}\lambda^1_{k_{t+1}}\big(Ak_t + B\bar\mu(k_t)\big),\qquad
  \bar C(\tau) = \sum_{t<N}\gamma^t c\big(k_t,\bar\mu(k_t)\big).
\]
$\bar p(\tau)$ is the probability of following $\tau$ when playing $\bar\mu$ in $P_\infty$, and it is positive only for
finitely many trajectories, because at each step the chain jumps to one of the $2^d$ corners of a cell. The sums over
$\tau$ run over those. Applying the equation at $k_0 = k$, then at each $k_1$, and so on up to $k_{N-1}$, as in the
proof of Lemma~\ref{lem:upper} but with equalities, and using that $\bar U \ge 0$,
\[
  \bar U(k) = \sum_\tau \bar p(\tau)\big(\bar C(\tau) + \gamma^N\,\bar U(k_N)\big) \ge \sum_\tau \bar p(\tau)\,\bar C(\tau).
\]
The right-hand side is the cost of $\bar\mu$ over $N$ steps in $P_\infty$. The inequality holds for every $N$, so in
particular it holds in the limit $N \to \infty$, where the right-hand side tends to the cost of $\bar\mu$, because the
costs are nonnegative. Hence $\bar U(k)$ is at least the cost of $\bar\mu$, which is at least $U_\infty(k)$, because
$U_\infty(k)$ is the infimum over the policies. In particular,
$\liminf_M U_M(k_\star) = \bar U(k_\star) \ge U_\infty(k_\star)$.
\end{proof}

\end{document}